\documentclass[12pt,a4paper,reqno]{amsart}
\usepackage[T1]{fontenc}
\ifdefined\XeTeXversion\else\usepackage[utf8]{inputenc}\fi
\usepackage{lmodern,amssymb,mathtools,microtype}
\usepackage[textwidth=177mm,textheight=263mm,centering,headheight=14pt,headsep=6mm]{geometry}
\usepackage[hidelinks,pdfencoding=auto]{hyperref}
\hypersetup{pdftitle={Invariant Subspaces of Paranormal Operators},
 pdfauthor={Zakariae Aznay, Fadil Chabbabi, Hassan Zariouh},
 pdfsubject={Operator theory on Hilbert space},
 pdfkeywords={Invariant subspace problem, paranormal operator, hyponormal operator, Fredholm index}}
\allowdisplaybreaks[1]
\newtheorem{thm}{Theorem}
\newtheorem{lem}[thm]{Lemma}
\newtheorem{prop}[thm]{Proposition}
\newcommand{\C}{\mathbb C}
\newcommand{\R}{\mathbb R}
\newcommand{\HS}{\mathcal S_2}
\newcommand{\TC}{\mathcal S_1}
\newcommand{\n}[1]{\lVert #1\rVert}
\newcommand{\ip}[2]{\langle #1,#2\rangle}
\newcommand{\dd}{\,d}
\newcommand{\dm}{\,d\mu}
\newcommand{\eps}{\varepsilon}
\newcommand{\one}{\mathbf 1}
\newcommand{\E}{\mathbb E}
\newcommand{\Ls}{\mathcal L}
\newcommand{\dA}{\,dA_{\rm pl}}
\DeclareMathOperator{\ind}{ind}
\DeclareMathOperator{\tr}{tr}
\DeclareMathOperator{\rank}{rank}
\newcommand{\range}[1]{\mathcal{R}(#1)}
\DeclareMathOperator{\re}{Re}
\makeatletter
\def\@settitle{%
  {\centering\normalfont\fontsize{19}{23}\selectfont\@title\par}}
\def\@setauthors{%
  \vspace{15pt}%
  {\centering\large
Zakariae Aznay$^{1}$\qquad Fadil Chabbabi$^{1}$\qquad Hassan Zariouh$^{2}$\par
\vspace{6pt}\small
$^{1}$Laboratory (A.F.N.L.A.), Department of Mathematics, Faculty of Sciences,\\
Abdelmalek Essaâdi University, Tétouan, Morocco\\
\href{mailto:aznay.zakariae@gmail.com}{\texttt{aznay.zakariae@gmail.com}}\qquad
\href{mailto:f.chabbabi@uae.ac.ma}{\texttt{f.chabbabi@uae.ac.ma}}\par
\vspace{5pt}
$^{2}$Department of Mathematics (CRMEFO), Laboratory (L. CS2A),\\
Faculty of Science, Mohammed I University, 60000 Oujda, Morocco\\
\href{mailto:h.zariouh@yahoo.fr}{\texttt{h.zariouh@yahoo.fr}}\par
}}
\renewenvironment{abstract}{%
  \global\setbox\abstractbox=\vbox\bgroup
    \normalfont\small
    \leftskip=.06\textwidth \rightskip=\leftskip
    \parindent=1.5em
    {\centering\bfseries\abstractname\par}
    \vspace{5pt}\indent\ignorespaces
}{\par\egroup}
\def\@setsubjclass{\textbf{Mathematics Subject Classification (2020).}\enspace\@subjclass\@addpunct.}
\def\@setkeywords{\textbf{Keywords.}\enspace\@keywords\@addpunct.}
\def\@maketitle{%
  \normalfont\normalsize
  \@settitle
  \@setauthors
  \vspace{21pt}%
  \box\abstractbox
  \vspace{12pt}%
  \begingroup
    \normalfont\fontsize{11.2}{13.5}\selectfont
    \noindent\@setsubjclass\par
    \vspace{2pt}%
    \noindent\@setkeywords\par
  \endgroup
  \vspace{2pt}}
\makeatother
\newcommand{\topicbreak}{\par\vspace{6pt plus 1pt minus 1pt}}
\title[Invariant subspaces of paranormal operators]{Invariant Subspaces of Paranormal Operators}
\author[Z. Aznay]{Zakariae Aznay}
\author[F. Chabbabi]{Fadil Chabbabi}
\author[H. Zariouh]{Hassan Zariouh}
\date{}

\begin{document}

\begin{abstract}
We prove that every paranormal operator on a complex Hilbert space of
dimension at least two has a nontrivial closed invariant subspace.
More generally, the conclusion holds for $T$ if $f(B)$ is paranormal
for $B=T$ or $T^*$, where $f$ is holomorphic near $\sigma(B)$ and
nonconstant on every neighborhood of $\sigma(B)$ in its domain.
\end{abstract}
\maketitle
\setlength{\abovedisplayskip}{6pt plus 2pt minus 1pt}
\setlength{\belowdisplayskip}{6pt plus 2pt minus 1pt}
\setlength{\jot}{3pt}

\section{Introduction}

The invariant subspace problem asks whether every bounded operator on a
complex Hilbert space of dimension at least two has a nontrivial closed
invariant subspace. The counterexample on $\ell^2$ in \cite{ClaudeISP}
settles the problem in the negative. Tao \cite{TaoISP} gives an exposition
of the construction. We prove that every paranormal operator, and hence
every hyponormal operator, has a nontrivial invariant subspace.

\topicbreak
Let $H$ be a complex Hilbert space with $\dim H\ge2$. Write
$\mathcal B(H,G)$ for the bounded linear operators from $H$ to a Hilbert
space $G$ and $\mathcal B(H)=\mathcal B(H,H)$. Inner products are linear
in the first variable. We denote the range of $B$ by $\range B$ and the
spectrum and point spectrum of $T$ by $\sigma(T)$ and $\sigma_p(T)$.

Throughout, invariant subspaces are understood to be closed and are
called nontrivial if they differ from $\{0\}$ and $H$. An operator
$T\in\mathcal B(H)$ is \emph{hyponormal} if $T^*T\ge TT^*$ and
\emph{paranormal} if
\[
                  \n{Tx}^2\le\n{T^2x}\,\n x\qquad(x\in H).
\]
Istr\u{a}\c{t}escu, Saitô and Yoshino \cite{ISY} studied paranormal
operators under the name of class $(N)$. Furuta \cite[Theorem~2]{Furuta}
introduced the present terminology and proved that the class of
paranormal operators properly contains the hyponormal operators.

\topicbreak
A subnormal operator is the restriction of a normal operator to an
invariant subspace. Every subnormal operator is hyponormal, and the
converse fails \cite[Problem~203]{Halmos}. Brown \cite{Brown78} proved
in 1978 that every subnormal operator has a nontrivial invariant subspace.
Nakamura \cite[Theorems~1 and~2]{Nakamura} gave sufficient conditions
in terms of the principal function of a pure hyponormal operator.
Here \emph{pure} means that no nonzero reducing subspace carries a
normal restriction.

\topicbreak
For a compact set $K\subset\C$, let $R(K)$ be the uniform closure in
$C(K)$ of the rational functions with poles off $K$. In 1987 Brown
\cite{Brown87} proved that a hyponormal operator $T$ with spectrum $K$
has a nontrivial invariant subspace whenever $R(K)\ne C(K)$. This includes
the case where $K$ has nonempty interior. Positive area alone does not
imply $R(K)\ne C(K)$ \cite[Example~2.9]{MT}.

Liu and Mecheri \cite{LM} identified an error in a proposed proof for
all hyponormal operators. In infinite dimension, Müller and Tomilov
\cite[Corollary~2.1 and Remark~2.2]{MT} proved the result when the
polynomial hull of $K$ is convex. On a separable infinite-dimensional
space, Clemente and Gallardo-Gutiérrez \cite[Theorem~2.6]{CG} obtained
a nontrivial hyperinvariant subspace for every nonscalar hyponormal
operator that is a trace-class perturbation of a tridiagonal operator.

\topicbreak
For a paranormal contraction $T$ ($\n T\le1$), Duggal, Kubrusly and Levan
\cite[Theorem~1]{DKL} showed that the absence of a nontrivial invariant
subspace implies
\[
 \n{Tx}<\n x\quad(x\ne0),\qquad
 (T^{*2}T^2-2T^*T+I)^n x\longrightarrow0\quad(x\in H).
\]

\topicbreak
A subspace invariant for $f(T)$ need not be invariant for $T$. For
separable infinite-dimensional $H$, Ji, Jiang and Wang
\cite[Theorem~3.2]{JJW} proved that $T$ has a nontrivial invariant
subspace if $f$ is nonconstant and holomorphic on a connected
neighborhood of $\sigma(T)$ and $f(T)$ is a trace-class perturbation
of a subnormal operator. We use the holomorphic functional calculus
of \cite[Definition~10.26 and Theorems~10.27--10.28]{Rudin}.

\begin{thm}\label{main}
Let $H$ be a complex Hilbert space of dimension at least two,
$T\in\mathcal B(H)$ and $B\in\{T,T^*\}$. Suppose that $f$
is holomorphic on an open set $\Omega_0$ containing $\sigma(B)$
and is nonconstant on every open neighborhood of $\sigma(B)$ contained
in $\Omega_0$. If $f(B)$ is paranormal, then $T$ has a nontrivial
closed invariant subspace.
\end{thm}

The choice $f(z)=z$ gives the paranormal case without any restriction on $\sigma(T)$.
The theorem also applies when $f(T)^*$ is paranormal, since
$f(T)^*=f^\#(T^*)$ with $f^\#(z)=\overline{f(\bar z)}$ on the
reflected domain.

\topicbreak
For an outline of the proof, take $B=T$ and put $A=f(T)$.
We may assume that $T$ is cyclic and $A^*$ has no eigenvalues.
Lemma~\ref{reduction} gives a decomposition $A=S-K$ with $S$
hyponormal, $K$ Hilbert--Schmidt and $S^*S-SS^*$ of trace class. The
Berger--Shaw theorem \cite{BS} would give the trace estimate if $S$
were cyclic. We obtain it directly from a cyclic vector for $T$.

Our aim is to construct, on a compact set $E$ of positive area, a
nonzero compact operator
\[
 X:H\longrightarrow L^2(E,\mu),\qquad XA=M_zX ,
\]
where $\mu$ is planar area divided by $\pi$ and $M_z$ is multiplication
by the coordinate function. A representation $(Xh)(z)=\ip h{y(z)}$
by vectors $y(z)\in H$ would give
\[
 \ip h{(A-zI)^*y(z)}=0\quad\text{for almost every }z\in E
 \qquad(h\in H).
\]
Taking $h$ in a countable dense subset would force $y(z)=0$ almost
everywhere. We therefore use vector fields only for approximants
$X_k$ that converge to $X$ in operator norm.

In Section~\ref{growthsection} we use the principal function of $S$ to
compare determinants at scales $s$ and $s/2$. For $R_z=|S-zI|$, this
comparison yields a single $\delta\in(0,1)$ such that the operator
\[
 R_z^{-\delta}(S-zI)^*R_z^{\delta-1}
\]
has a bounded Fredholm extension of positive index for every $z\in E$.
Replacing $S$ by $A$ in the middle factor changes the extension by a
compact operator. The kernel of the resulting Fredholm operator
supplies the vectors used to define $X_k$.

On a smaller set of positive area, a local inverse $\psi$ of $f$ gives
a compact operator $Y$ and a vector $x$ with $YA=M_zY$, $YT=M_\psi Y$
and $Yx=1$. We then vary a vector $h$ and a probability measure
$\sigma$ together to decrease $\int_E|Yh|\dd\sigma$. Averaging independent
copies of a random correction controls the changes in $h$ and in the
vector representing $u\mapsto\int_E Yu\dd\sigma$. The limits $h,y\in H$
satisfy
\[
 h\ne0,\qquad \ip xy=1,\qquad \ip{p(T)h}y=0\quad(p\in\C[z]).
\]
The closed polynomial orbit of $h$ is then contained in $y^\perp$.

\section{Reduction to a hyponormal operator}

It suffices to treat $B=T$. Indeed, the orthogonal complement of a
$T^*$-invariant subspace is $T$-invariant. An eigenvector of $T$ or
$T^*$ gives an invariant line or hyperplane for $T$, respectively.
If $\sigma(T)$ is disconnected, a Riesz projection onto one part of a
separation of $\sigma(T)$ has nonzero proper invariant range
\cite[Ch.~III, Theorem~6.17]{Kato}. We may therefore assume that
\[
 \ker(T-\lambda I)=\ker(T^*-\bar\lambda I)=\{0\}\quad(\lambda\in\C),
 \qquad \sigma(T)\ \text{is connected}.
\]
Let $\Omega$ be the component of $\Omega_0$ containing $\sigma(T)$.
The hypothesis on $f$ makes $f|_\Omega$ nonconstant.

Fix $x_0\ne0$. Its closed polynomial orbit is a nontrivial invariant
subspace unless
\begin{equation}\label{cyclic}
             \overline{\{p(T)x_0:p\in\C[z]\}}=H .
\end{equation}
In this case $H$ is separable, and $\dim H=\infty$ because $T$ has
no eigenvalues.

Put $A=f(T)$. Applying the point spectrum mapping theorem
\cite[Theorem~10.33(d)]{Rudin} to $f$ on $\Omega$ and to $f^\#$
on the reflected component gives
\[
 \sigma_p(A)=f(\sigma_p(T))=\varnothing,\qquad
 \sigma_p(A^*)=f^\#(\sigma_p(T^*))=\varnothing.
\]
If $A$ is normal, $TA=AT$ implies that $T$ commutes with every
spectral projection of $A$ \cite[Theorem~12.23]{Rudin}. As $A$ is
nonscalar, one of these projections has nonzero proper range. We may
therefore assume that $A$ is nonnormal.

For an operator $B$ between Hilbert spaces, put $|B|=(B^*B)^{1/2}$.
The norms on the trace class $\TC$ and the Hilbert--Schmidt class $\HS$
are given by
\[
 \n B_r=\big(\tr|B|^r\big)^{1/r}\qquad (B\in\mathcal S_r,\ r=1,2).
\]
We use the ideal inequalities, trace duality and cyclicity of the trace
\cite[Chs.~1--3]{Simon}. Projections below are orthogonal.
For a self-adjoint operator $B$, $\one_D(B)$ denotes its spectral
projection for the Borel set $D$ \cite[Ch.~12]{Rudin}. We write
$a\lesssim b$ for $a\le Cb$ with $C$ independent of the variables
under consideration, and $a\asymp b$ for the two-sided estimate.

For $S\in\mathcal B(H)$, put $D_S=S^*S-SS^*$.

\begin{lem}\label{reduction}
Suppose that \eqref{cyclic} holds and that $A=f(T)$ is paranormal and
nonnormal. There are $S,K\in \mathcal{B}(H)$ such that
\begin{equation}\label{pair}
 A=S-K,\qquad K^*A+A^*K=0,\qquad K^*K\le D_S,\qquad 0<\tr D_S<\infty .
\end{equation}
\end{lem}

\begin{proof}
We first prove that
\begin{equation}\label{tracebound}
 |\tr(A^*AX)|\le\n{A^2X}_1
 \qquad(X=X^*,\ \rank X<\infty).
\end{equation}
Fix such an $X\ne0$. Let $F=\range X$ and $m=\dim F$. As
$F^\perp=\ker X$, the operator $|A^2X|$ vanishes on $F^\perp$ and
leaves $F$ invariant. For $\eps>0$ put
\[
 D=|A^2X|\big|_F+\eps I_F.
\]
Diagonalize the self-adjoint operator $D^{-1/2}XD^{-1/2}$ on $F$.
For a suitable orthonormal basis $(e_j)_{j=1}^m$ of $F$,
\[
 D^{-1/2}XD^{-1/2}e_j=\lambda_j e_j,\qquad \lambda_j\in\R.
\]
Write $(x\otimes y)h=\ip hy x$. With $x_j=D^{1/2}e_j$ and
$u_j=D^{-1/2}e_j$, we have
\[
 X=\sum_{j=1}^m\lambda_j x_j\otimes x_j,\qquad
 Xu_j=\lambda_jx_j,\qquad Du_j=x_j.
\]
On $F$, $D^2-|A^2X|^2=2\eps |A^2X|+\eps^2 I_F\ge0$. Hence
\[
 |\lambda_j|\n{A^2x_j}=\n{A^2Xu_j}=\n{|A^2X|u_j}\le\n{Du_j}=\n{x_j}.
\]
By paranormality,
\begin{align*}
 |\tr(A^*AX)|
 &\le\sum_{j=1}^m|\lambda_j|\n{Ax_j}^2
 \le\sum_{j=1}^m|\lambda_j|\n{A^2x_j}\n{x_j}\\
 &\le\sum_{j=1}^m\n{x_j}^2=\tr_F D=\n{A^2X}_1+m\eps.
\end{align*}
Letting $\eps\downarrow0$ gives \eqref{tracebound}.

For $X=X^*$ of finite rank, $\tr(A^*AX)$ is real by cyclicity of the trace.
Set
\[
                 \varphi(A^2X)=\tr(A^*AX).
\]
By \eqref{tracebound}, $\varphi$ is a well-defined real-linear functional
of norm at most one on the real subspace
$\{A^2X:X=X^*,\ \rank X<\infty\}$ of $\TC$.
Extend $\varphi$ to the real space underlying $\TC$ by the Hahn--Banach theorem
\cite[Theorem~3.2]{Rudin}, preserving its norm.
The complex linear functional $\Phi(Y)=\varphi(Y)-i\varphi(iY)$ satisfies
\[
 |\Phi(Y)|=\sup_{\theta\in\R}\varphi(e^{i\theta}Y)\le\n Y_1.
\]
By trace duality \cite[Ch.~3, Theorem~3.2]{Simon}, there is a contraction
$V\in\mathcal B(H)$ such that $\Phi(Y)=\tr(VY)$ for all $Y\in\TC$.
For $X=x\otimes x$ we obtain
\[
 \n{Ax}^2=\varphi(A^2X)=\re\tr(VA^2X)=\re\ip{VA^2x}x .
\]
Hence $VA^2+A^{*2}V^*=2A^*A$ by polarization.

Put $S^*=VA$ and $K=S-A$. Then
\[
 K^*A+A^*K=S^*A+A^*S-2A^*A=VA^2+A^{*2}V^*-2A^*A=0.
\]
Consequently,
\[
 S^*S=(A+K)^*(A+K)=A^*A+K^*K,\qquad
 SS^*=A^*V^*VA\le A^*A.
\]
Thus $D_S=A^*A-SS^*+K^*K\ge K^*K$. If $D_S=0$, then $K=0$
and $A=S$ is normal, a contradiction.

For $n\ge1$, let $\Pi_n$ be the orthogonal projection onto
\[
 \operatorname{span}\{x_0,Tx_0,\ldots,T^{n-1}x_0\}
 =\{p(T)x_0:\deg p<n\}.
\]
By \eqref{cyclic}, $\Pi_n\to I$ strongly. Put $P=\Pi_n$ and $Q=I-P$.
To bound $\n{QAP}_1$ uniformly in $n$, we use the resolvent of $T$.

Fix $\lambda\notin\sigma(T)$ and write $V_\lambda=\lambda I-T$.
If $\deg p<n$, write $p(t)=p(\lambda)+(t-\lambda)q(t)$. Since $q(T)x_0\in PH$,
\[
 QV_\lambda^{-1}p(T)x_0
 =p(\lambda)QV_\lambda^{-1}x_0-Qq(T)x_0
 =p(\lambda)QV_\lambda^{-1}x_0 .
\]
Hence $\rank(QV_\lambda^{-1}P)\le1$ and
$\n{QV_\lambda^{-1}P}_1=\n{QV_\lambda^{-1}P}\le\n{V_\lambda^{-1}}$.
Choose a finite system $\Gamma$ of closed rectifiable curves in
$\Omega\setminus\sigma(T)$ with winding number one on $\sigma(T)$ and
zero outside $\Omega$. By the holomorphic functional calculus
\cite[Definition~10.26]{Rudin},
\[
       A=f(T)=\frac{1}{2\pi i}\int_\Gamma f(\lambda)V_\lambda^{-1}\dd\lambda .
\]
The integrand after compression is trace-norm continuous, since
\[
 \n{Q(V_\lambda^{-1}-V_\zeta^{-1})P}_1
 \le 2\n{V_\lambda^{-1}-V_\zeta^{-1}}\qquad(\lambda,\zeta\in\Gamma).
\]
It follows that
\begin{align*}
 QAP&=\frac{1}{2\pi i}\int_\Gamma f(\lambda)QV_\lambda^{-1}P\dd\lambda,\\
 \n{QAP}_1&\le\frac{1}{2\pi}\int_\Gamma |f(\lambda)|\,\n{QV_\lambda^{-1}P}_1\,|d\lambda|\\
 &\le\frac{1}{2\pi}\int_\Gamma |f(\lambda)|\,\n{V_\lambda^{-1}}\,|d\lambda|=:c_f .
\end{align*}
The contour is fixed, so $c_f$ is independent of $n$.

Cancelling the terms in $\n{PSP}_2^2$ gives
\[
 \tr(PD_SP)=\n{SP}_2^2-\n{PS}_2^2
 =\n{QSP}_2^2-\n{PSQ}_2^2.
\]
Expand $QSP=QAP+QKP$. Since
$\n{KP}_2^2=\n{PKP}_2^2+\n{QKP}_2^2$,
\begin{align*}
 \tr\big(P(D_S-K^*K)P\big)+\n{PKP}_2^2
 &=\tr(PD_SP)-\n{QKP}_2^2\\
 &=\n{QAP}_2^2+2\re\tr(PK^*QAP)-\n{PSQ}_2^2\\
 &\le\n{QAP}_1^2+2\n K\,\n{QAP}_1
 \le c_f^2+2\n K c_f .
\end{align*}
A polynomial relation among the $T^jx_0$ would make the orbit in
\eqref{cyclic} finite dimensional. Gram--Schmidt therefore gives an
orthonormal basis $(b_j)_{j\ge1}$ with
$\Pi_n H=\operatorname{span}\{b_1,\ldots,b_n\}$. In this basis,
\[
 \n{\Pi_n K\Pi_n}_2^2=\sum_{i,j=1}^n|\ip{Kb_j}{b_i}|^2
 \uparrow\sum_{j\ge1}\n{Kb_j}^2=\tr(K^*K).
\]
For $D_S-K^*K\ge0$, the other term increases to
$\sum_{j\ge1}\ip{(D_S-K^*K)b_j}{b_j}$. Taking limits, we obtain
\[
 0<\tr D_S=\tr(D_S-K^*K)+\tr(K^*K)\le c_f^2+2\n K c_f<\infty.
 \qedhere
\]
\end{proof}

\section{The principal function and resolvent estimates}\label{growthsection}

Let $S,K$ be as in Lemma~\ref{reduction}. Put $C=D_S^{1/2}$.
By \eqref{pair}, $C,K\in\HS$ and $C\ne0$. For $z\in\C$ put
\[
 Z_z=S-zI,\qquad R_z=|Z_z|,\qquad R_{*,z}=|Z_z^*|.
\]
Writing $Z,R,R_*$ for $Z_z,R_z,R_{*,z}$, we have
$R^2-R_*^2=S^*S-SS^*=C^2$. Hence
\[
 \n{Rh}^2=\n{Z^*h}^2+\n{Ch}^2,\qquad
 \n{Kh}\le\n{Ch}\le\n{Rh}\qquad(h\in H).
\]
For $s>0$ set
\[
 P_s=(R^2+s^2I)^{-1},\qquad Q_s=(R_*^2+s^2I)^{-1},
\]
\[
 L(z,s)=I+CQ_sC,\qquad u(z,s)=\tr\log L(z,s).
\]
We often omit $z$ and $s$. Write $d\mu=\pi^{-1}dA_{\rm pl}$, where
$A_{\rm pl}$ denotes planar Lebesgue measure. As $CQ_sC$ is positive
and of trace class, $0\le\log L\le L-I$. The identities for the
Fredholm determinant \cite[Ch.~3]{Simon} give
\[
 e^{u(z,s)}=\det(I+CQ_sC)=\det(I+C^2Q_s).
\]
Let $H_{\rm p}$ be the smallest reducing subspace of $S$ containing
$\range C$. If $M$ reduces $S$ and $S|_M$ is normal, then
\[
 C^2|_M=0,\qquad M\subseteq\ker C=(\range C)^\perp,\qquad
 H_{\rm p}\subseteq M^\perp .
\]
The last inclusion holds because $M^\perp$ reduces $S$ and contains
$\range C$. Also $H_{\rm p}^\perp\subseteq\ker C$. Relative to
$H_{\rm p}\oplus H_{\rm p}^\perp$ we obtain
\[
 S=S_{\rm p}\oplus S_{\rm n},\qquad D_S=D_{S_{\rm p}}\oplus0,\qquad
 L(z,s)=L_{\rm p}(z,s)\oplus I ,
\]
where $S_{\rm p}$ is pure, $S_{\rm n}$ is normal and $L_{\rm p}$ is
defined as $L$ with $S_{\rm p}$ in place of $S$.

Let $g\ge0$ be the integrable principal function of $S_{\rm p}$ in
the normalization of Nakamura \cite[pp.~2--3]{Nakamura}. The principal
function of $S_{\rm p}-zI$ is $\zeta\mapsto g(z+\zeta)$. The determinant
identity in the proof of \cite[Lemma~1]{Nakamura}, with parameter $s^2$,
gives
\begin{equation}\label{principal}
 \begin{aligned}
 u(z,s)&=\log\det L_{\rm p}(z,s)
 =\frac1\pi\int_{\C}\frac{g(z+\zeta)}{|\zeta|^2+s^2}\dA(\zeta)\\
 &=\int_{\C}\frac{g(y)}{|z-y|^2+s^2}\dm(y)
 \qquad(z\in\C,\ s>0).
 \end{aligned}
\end{equation}
See also Carey and Pincus \cite[\S7]{CP}. The extra hypothesis in
Nakamura's lemma enters only in the bound as $s\downarrow0$.
As $C\ne0$ and $Q_s$ is positive and invertible, $u(z,s)>0$.
In particular, $\mu\{g>0\}>0$.

Fix an orthonormal basis $(e_i)_{i\ge1}$ of $H$. For $j\ge1$ let
$V_j:\C^j\to H$ have columns $e_1,\ldots,e_j$. Put
\[
 H_j=V_j\C^j,\qquad G_j=V_j^*LV_j,\qquad
 u_j=\log\det G_j,\qquad H_0=\{0\},\qquad u_0=0.
\]
The projections $P^{(j)}=V_jV_j^*$ converge strongly to $I$.
Approximating $L-I$ in trace norm by finite-rank operators gives
$\n{P^{(j)}(L-I)P^{(j)}-(L-I)}_1\to0$. By continuity of the
Fredholm determinant \cite[Chs.~2--3]{Simon},
\[
 e^{u_j}=\det\big(I+P^{(j)}(L-I)P^{(j)}\big)\longrightarrow e^u .
\]
For $i\ge1$ let $r_i(s)=\operatorname{dist}(L^{1/2}e_i,L^{1/2}H_{i-1})$.
Since $G_i$ is the Gram matrix of $L^{1/2}e_1,\ldots,L^{1/2}e_i$,
Gram--Schmidt gives
\begin{equation}\label{gram}
 \exp(u_i-u_{i-1})=r_i(s)^2
 =\inf_{v\in H_{i-1}}\ip{L(z,s)(e_i-v)}{e_i-v}\ge1 .
\end{equation}
The last inequality uses $L\ge I$ and $e_i\perp H_{i-1}$. Thus
$u_j\uparrow u$. Put $\ell_j(z,s)=u(z,s)-u_j(z,s)$ for $j\ge0$.
We need the change in $\ell_j$ when $s$ is replaced by $s/2$.

\begin{lem}\label{growth}
There are measurable functions $c_j\ge0$, $j\ge0$, such that for almost
every $z$,
\begin{equation}\label{mass}
 c_0(z)=2g(z),\qquad c_j(z)\downarrow0,\qquad
 \lim_{s\downarrow0}\big(\ell_j(z,s/2)-\ell_j(z,s)\big)=c_j(z)\log2\quad(j\ge0).
\end{equation}
\end{lem}

\begin{proof}
Put $s=|w|$ with $w\in\C$ and $\Sigma=\C\times\{0\}\subset\C^2=\R^4$.
The kernel in \eqref{principal} is then
$|(z,w)-(y,0)|^{-2}$, which is harmonic in $\R^4$ away from $(y,0)$.
We regard $L,u,u_j$ as functions of $(z,w)$ off $\Sigma$.
For $\zeta=x+iy$ put
\[
 \partial_\zeta=\tfrac12(\partial_x-i\partial_y),\qquad
 \partial_{\bar\zeta}=\tfrac12(\partial_x+i\partial_y),\qquad
 \Delta=4(\partial_{\bar z}\partial_z+\partial_{\bar w}\partial_w).
\]
Write $P=P_s$ and $Q=Q_s$. Then
\[
 P^{-1}QC=(Q^{-1}+C^2)QC=C(I+CQC)=CL,\qquad PC=QCL^{-1}.
\]
Consequently,
\begin{equation}\label{res}
 Q-P=PC^2Q=QCL^{-1}CQ,\qquad CPC=I-L^{-1}.
\end{equation}
Since $Q^{-1}=ZZ^*+|w|^2 I$, differentiation of $QQ^{-1}=I$ gives
\begin{align*}
 \partial_zQ&=QZ^*Q,&
 \partial_{\bar z}\partial_zQ&=Q(ZQZ^*+Z^*QZ-I)Q,\\
 \partial_wQ&=-\bar wQ^2,&
 \partial_{\bar w}\partial_wQ&=Q(2s^2Q-I)Q.
\end{align*}
From $ZP^{-1}=Q^{-1}Z$ we get $ZP=QZ$, whence
\[
 ZPZ^*=QZZ^*=I-s^2Q,\qquad Z^*QZ=Z^*ZP=I-s^2P .
\]
It follows that
\begin{align*}
 \tfrac14\Delta Q
 &=Q(ZQZ^*+Z^*QZ-2I+2s^2Q)Q\\
 &=Q\big[Z(Q-P)Z^*+s^2(Q-P)\big]Q .
\end{align*}
Since $\partial_zL=CQZ^*QC$ and $\partial_wL=-\bar wCQ^2C$,
\eqref{res} gives
\begin{align*}
 \tfrac14\Delta L
 &=CQZ(Q-P)Z^*QC+s^2CQ(Q-P)QC\\
 &=(CQZ^*QC)^*L^{-1}(CQZ^*QC)+s^2(CQ^2C)L^{-1}(CQ^2C)\\
 &=\sum_{\zeta=z,w}(\partial_\zeta L)^*L^{-1}\partial_\zeta L .
\end{align*}
For $j\ge1$ put $U=L^{1/2}V_jG_j^{-1/2}$ and $\mathcal P_j=UU^*$.
Since $U^*U=I$, $\mathcal P_j$ is the orthogonal projection onto $L^{1/2}H_j$.
For $B_\zeta=L^{-1/2}(\partial_\zeta L)V_jG_j^{-1/2}$,
\[
 U^*B_\zeta=G_j^{-1/2}(\partial_\zeta G_j)G_j^{-1/2}.
\]
By Jacobi's formula, $\partial_\zeta u_j=\tr(G_j^{-1}\partial_\zeta G_j)$.
Using $\partial_{\bar\zeta}G_j=(\partial_\zeta G_j)^*$ and
$\partial_{\bar\zeta}G_j^{-1}=-G_j^{-1}(\partial_{\bar\zeta}G_j)G_j^{-1}$, we obtain
\begin{align*}
 \tfrac14\Delta u_j
 &=\tr\big(G_j^{-1}V_j^*(\tfrac14\Delta L)V_j\big)
    -\sum_{\zeta=z,w}\n{G_j^{-1/2}(\partial_\zeta G_j)G_j^{-1/2}}_2^2\\
 &=\sum_{\zeta=z,w}\left(\n{B_\zeta}_2^2-\n{U^*B_\zeta}_2^2\right)
 =\sum_{\zeta=z,w}\n{(I-\mathcal P_j)B_\zeta}_2^2\ge0 .
\end{align*}

Put $\tau=A_{\rm pl}\otimes\delta_0$ on $\Sigma$. For
$N(a)=(4\pi^2|a|^2)^{-1}$, we have $-\Delta N=\delta_0$ in $\R^4$
\cite[Ch.~I, (3.22)]{Dem}. By \eqref{principal} and $d\mu=\pi^{-1}dA_{\rm pl}$,
\[
 u=4\pi N*(g\,\tau)\in L^1_{\rm loc}(\R^4),\qquad
 -\Delta u=4\pi g\,\tau
\]
in the sense of distributions.

For every $j\ge0$ we have, on $\R^4\setminus\Sigma$,
\[
       u_j-u=-\ell_j\le0,\qquad \Delta(u_j-u)=\Delta u_j\ge0 .
\]
The function $(z,w)\mapsto\log|w|$ is subharmonic with pole set $\Sigma$
\cite[Ch.~I, Example~5.12 and Definition~5.22]{Dem}. Thus $\Sigma$ is
closed and polar. By \cite[Ch.~I, Theorem~5.23]{Dem}, the subharmonic
function $-\ell_j$, bounded above by zero, extends across $\Sigma$.
The extension represents the distribution $-\ell_j$ because
$0\le\ell_j\le u\in L^1_{\rm loc}$ off $\Sigma$ and $\Sigma$ has
four-dimensional measure zero.

It follows that $\rho_j=-\Delta\ell_j$ is a positive Radon measure
\cite[Ch.~I, Corollary~4.19]{Dem}. Its Lebesgue decomposition relative to $\tau$
\cite[Theorem~2.17, applied locally]{Mattila} is
\[
 \rho_j=2\pi c_j\,\tau+\rho_j^\perp,\qquad c_j\ge0,\qquad
 \rho_j^\perp\perp\tau,\qquad c_0=2g .
\]
For a compact set $K'\subset\C$ choose $\chi\in C_c^\infty(\R^4)$ with
$\chi\ge\one_{K'\times\{0\}}$. Since $\ell_j\downarrow0$ almost
everywhere and $|\ell_j\Delta\chi|\le u|\Delta\chi|$, we obtain
\[
 0\le 2\pi\int_{K'}c_j\dA\le\rho_j(K'\times\{0\})
 \le -\int_{\R^4}\ell_j\Delta\chi\dd V\longrightarrow0 ,
\]
where $V$ is four-dimensional volume.

Fix $j\ge0$. For $x=(z,0)$ we have $\tau(B(x,r))=\pi r^2$.
By differentiation of measures \cite[Theorem~2.12 and Remark~2.15(3)]{Mattila},
for almost every $z$,
\begin{equation}\label{diff}
 \rho_j^\perp(B(x,r))=o(r^2),\qquad
 \int_{|y-z|<r}|c_j(y)-c_j(z)|\dA(y)=o(r^2)
                      \quad(r\downarrow0).
\end{equation}
Fix such a $z$. To cancel the density of $\rho_j$ at $x$, put
$c=c_j(z)$ and $v(y,w)=\ell_j(y,|w|)+c\log|w|$. Then
\[
 v(z,s/2)-v(z,s)=\ell_j(z,s/2)-\ell_j(z,s)-c\log2 .
\]
The identity $\Delta\log|w|=2\pi\tau$ \cite[Ch.~I, (3.22)]{Dem} gives
$\Delta v=2\pi(c-c_j)\tau-\rho_j^\perp$. By \eqref{diff},
\[
 |\Delta v|(B(x,r))\le \rho_j^\perp(B(x,r))+
 2\pi\int_{|y-z|<r}|c_j(y)-c|\dA(y)=o(r^2).
\]

We first compare the two values of $v$ after smoothing at scale $\eps s$.
Choose a nonnegative radial $\phi\in C_c^\infty(B(0,1))$ of integral one in $\R^4$.
For $r>0$ put
\[
 \phi_r(a)=r^{-4}\phi(a/r),\qquad M_r(a)=\frac{a}{r}\phi_r(a),\qquad
 v_r=v*\phi_r .
\]
Differentiating with respect to $r$ gives
\[
 \partial_r\phi_r(a)
 =-\frac{4\phi_r(a)+a\cdot\nabla\phi_r(a)}{r}
 =-\operatorname{div}M_r(a).
\]
Since $\phi_r$ is radial, $a_k\partial_i\phi_r=a_i\partial_k\phi_r$.
Thus $\partial_i(M_r)_k=\partial_k(M_r)_i$, so
\[
 \partial_i\operatorname{div}M_r
 =\sum_{k=1}^4\partial_k\partial_i(M_r)_k
 =\sum_{k=1}^4\partial_k^2(M_r)_i=\Delta(M_r)_i .
\]
It follows that $\partial_r\nabla\phi_r=-\Delta M_r$. Differentiating
the convolution gives
\[
 \partial_r\nabla v_r=-v*(\Delta M_r)=-(\Delta v)*M_r .
\]
Since $M_r$ is supported in $B(0,r)$ and $|M_r|\le r^{-4}\n{\phi}_\infty$,
\[
 |\partial_r\nabla v_r(p)|\le r^{-4}\n{\phi}_\infty\,|\Delta v|(B(p,r)).
\]

Fix $0<\eps<1/8$ and put
\[
 \omega_\eps(a)=\sup_{0<r\le a}
 \frac{|\Delta v|(B(x,(1+\eps^{-1})r))}{r^2}
 \longrightarrow0\qquad(a\downarrow0).
\]
For $0<s<a<1$, $|p-x|\le s$ and $\eps s\le r\le a$, we have
$B(p,r)\subset B(x,(1+\eps^{-1})r)$. Integration in $r$ gives
\begin{align*}
 s\sup_{|p-x|\le s}|\nabla v_{\eps s}(p)|
 &\le s\sup_{|p-x|\le1}|\nabla v_a(p)|
   +s\n{\phi}_\infty\omega_\eps(a)\int_{\eps s}^{a}\frac{\dd r}{r^2}\\
 &\le s\sup_{|p-x|\le1}|\nabla v_a(p)|
   +\eps^{-1}\n{\phi}_\infty\omega_\eps(a).
\end{align*}
Let $s\downarrow0$ with $a$ fixed, then let $a\downarrow0$.
For $p_d=(z,sd)$, $d\in\{1/2,1\}$, this yields
\[
 |v_{\eps s}(p_{1/2})-v_{\eps s}(p_1)|
 \le \frac{s}{2}\sup_{|p-x|\le s}|\nabla v_{\eps s}(p)|\longrightarrow0.
\]

The function $u+c\log|w|$ is harmonic on $B(p_d,\eps s)\subset\R^4\setminus\Sigma$.
By the mean value property and the radiality of $\phi$,
\[
 v_{\eps s}(p_d)-v(p_d)=u_j(p_d)-(u_j*\phi_{\eps s})(p_d).
\]
For $(\xi,\eta)\in\C^2$ with $|(\xi,\eta)|<\eps$ and $q\in H$, the vectors
\[
 \big((Z-s\xi I)^*q,s|d+\eta|q\big),\qquad (Z^*q,sdq)
\]
have norms at least $3s\n q/8$. Their squared distance is
\[
 s^2\big(|\xi|^2+(|d+\eta|-d)^2\big)\n q^2
 \le s^2\big(|\xi|^2+|\eta|^2\big)\n q^2\le s^2\eps^2\n q^2 .
\]
Each norm is at most $D=1+3\eps$ times the other. Comparing their
squares, inverting and using $L=I+CQ_sC$, we get
\[
 D^{-2}L(z,sd)\le L(z+s\xi,s|d+\eta|)\le D^2L(z,sd).
\]
For $j\ge1$ let $G_j,G'_j$ be the two compressions at $(z,sd)$ and
$(z+s\xi,s|d+\eta|)$, respectively. Then
\[
 D^{-2}I\le G_j^{-1/2}G'_jG_j^{-1/2}\le D^2I
 \quad\Longrightarrow\quad
 D^{-2j}\le\frac{\det G'_j}{\det G_j}\le D^{2j}.
\]
Averaging the logarithms gives $|v_{\eps s}(p_d)-v(p_d)|\le2j\log D$,
also true for $j=0$ since $u_0=0$. Therefore
\begin{align*}
 \limsup_{s\downarrow0}|\ell_j(z,s/2)-\ell_j(z,s)-c\log2|
 &\le\limsup_{s\downarrow0}|v_{\eps s}(p_{1/2})-v_{\eps s}(p_1)|
      +4j\log D\\
 &=4j\log(1+3\eps).
\end{align*}
Let $\eps\downarrow0$ for fixed $j$. The limit in \eqref{mass} follows
for every $j$ on a common set of full measure.

Finally, $L(z,s)\le L(z,s/2)\le4L(z,s)$ by the spectral theorem.
By \eqref{gram}, $1\le r_i(s/2)^2/r_i(s)^2\le4$. Since
$u_i-u_{i-1}=\ell_{i-1}-\ell_i$, the limit just proved gives
\[
 \log\frac{r_i(s/2)^2}{r_i(s)^2}
 =\big(\ell_{i-1}(z,s/2)-\ell_{i-1}(z,s)\big)
  -\big(\ell_i(z,s/2)-\ell_i(z,s)\big)
 \longrightarrow (c_{i-1}(z)-c_i(z))\log2 .
\]
In particular, $0\le c_{i-1}-c_i\le2$ almost everywhere. The decreasing
limit of the $c_i$ is zero almost everywhere by their convergence to
zero in $L^1_{\rm loc}(\C)$.
\end{proof}

Put $s_k=2^{-k}$ for $k\ge0$. At a point $z$ where
Lemma~\ref{growth} holds, write
\[
 L_k=L(z,s_k),\quad r_{i,k}=r_i(s_k),\quad
 a_i=c_{i-1}-c_i.
\]
We have shown that
\begin{equation}\label{ratios}
 0\le a_i\le2,\qquad \sum_{i\ge1}a_i=2g(z),\qquad
 \frac{r_{i,k+1}^2}{r_{i,k}^2}\longrightarrow2^{a_i}.
\end{equation}

The change of scale in Proposition~\ref{fred} involves the operator
\[
 D_k=L_{k+1}^{-1/2}L_k^{1/2},\qquad D_kL_k^{-1/2}=L_{k+1}^{-1/2}.
\]
Since $L_k\le L_{k+1}$, inversion reverses the order and
\[
 D_k^*D_k=L_k^{1/2}L_{k+1}^{-1}L_k^{1/2}\le I .
\]
Apply Gram--Schmidt to $(L_k^{1/2}e_i)_{i\ge1}$, with positive
normalizing factors $r_{i,k}$. Since $L_k^{1/2}$ is invertible, this gives
an orthonormal basis $(f_{i,k})_{i\ge1}$. Write
\[
 E_{m,k}=L_k^{1/2}H_m=\operatorname{span}\{f_{1,k},\ldots,f_{m,k}\},
 \qquad F_{m,k}=E_{m,k}^\perp .
\]
We have
\[
 D_k^*L_{k+1}^{1/2}=L_k^{1/2},\qquad
 D_k^* E_{m,k+1}=E_{m,k},\qquad D_k F_{m,k}\subseteq F_{m,k+1}.
\]
Applying $D_k^*$ to
$r_{i,k+1} f_{i,k+1}-L_{k+1}^{1/2}e_i\in E_{i-1,k+1}$ gives
\begin{equation}\label{tri}
 D_k^* f_{i,k+1}-d_{i,k} f_{i,k}\in E_{i-1,k},\qquad
 d_{i,k}=\frac{r_{i,k}}{r_{i,k+1}}\longrightarrow2^{-a_i/2}.
\end{equation}
Thus the matrix of $D_k$ from $(f_{i,k})_i$ to $(f_{i,k+1})_i$
is lower triangular.

For $n>m$ let
\[
 B_{n,k}=\big(\ip{D_k f_{j,k}}{f_{i,k+1}}\big)_{m<i,j\le n}.
\]
As $\n{B_{n,k}}\le1$, its singular values satisfy
\[
 1\ge\sigma_1\ge\cdots\ge\sigma_{n-m}\ge
 \prod_{\ell=1}^{n-m}\sigma_\ell=|\det B_{n,k}|
 =\prod_{i=m+1}^n d_{i,k}.
\]
For $v=\sum_{j=m+1}^n b_j f_{j,k}$ and $b=(b_{m+1},\ldots,b_n)$,
this gives
\[
 \n{D_kv}^2\ge\sum_{i=m+1}^n|\ip{D_kv}{f_{i,k+1}}|^2
 =\n{B_{n,k}b}^2\ge|\det B_{n,k}|^2\n v^2 .
\]
By \eqref{gram} and \eqref{tri},
\begin{align*}
 |\det B_{n,k}|^2
 &=\prod_{i=m+1}^{n}\frac{r_{i,k}^2}{r_{i,k+1}^2}\\
 &=\exp\big((u_n-u_m)(z,s_k)-(u_n-u_m)(z,s_{k+1})\big)\\
 &\longrightarrow \exp\big(\ell_m(z,s_k)-\ell_m(z,s_{k+1})\big)=:q_{m,k}
 \qquad(n\to\infty).
\end{align*}
Fix $m,k$ and a finite linear combination $v$ of the $f_{j,k}$ with
$j>m$. The estimate holds for all $n$ beyond the largest index in $v$.
Let $n\to\infty$ and use density in $F_{m,k}$. Applying \eqref{mass} with $m$ fixed gives
\begin{equation}\label{tail}
 \n{D_kv}^2\ge q_{m,k}\n v^2\quad(v\in F_{m,k}),\qquad
 q_{m,k}\longrightarrow 2^{-c_m(z)} .
\end{equation}

We next estimate $s_k\n{KP_{s_k}}$ for use in Lemma~\ref{pert}.
Put $s=s_k$. Since $P_{s/2}-P_s=\tfrac34s^2P_{s/2}P_s\ge\tfrac34s^2P_s^2$,
\eqref{res} gives, for $b\in H$,
\begin{align*}
 \tfrac34s^2\n{P_sCb}^2
 &\le \ip{C(P_{s/2}-P_s)Cb}b
 =\ip{(L_k^{-1}-L_{k+1}^{-1})b}b\\
 &=\n{L_k^{-1/2}b}^2-\n{D_k L_k^{-1/2}b}^2 .
\end{align*}
Summing over $k$ gives
\[
 \tfrac34\sum_{k=0}^N s_k^2\n{P_{s_k}Cb}^2
 \le\ip{(L_0^{-1}-L_{N+1}^{-1})b}b\le\n b^2 .
\]
It follows that $T_k b\to0$ for each $b\in H$, where $T_k=s_kP_{s_k}C$.

If $b\perp H_m$, then
$\ip{L_k^{-1/2}b}{L_k^{1/2}h}=\ip b h=0$ for $h\in H_m$.
Thus $L_k^{-1/2}b\in F_{m,k}$ and \eqref{tail} gives
\[
 \tfrac34s^2\n{P_sCb}^2\le (1-q_{m,k})\n{L_k^{-1/2}b}^2
 \le (1-q_{m,k})\n b^2 .
\]
For each fixed $m$ we now have
\[
 \n{T_kP^{(m)}}^2\le\sum_{i=1}^m\n{T_ke_i}^2\xrightarrow[k\to\infty]{}0,
 \qquad
 \n{T_k(I-P^{(m)})}^2\le\tfrac43(1-q_{m,k}).
\]
Splitting $T_kT_k^*$ at $P^{(m)}$ and using \eqref{tail}, we obtain
\begin{align*}
 \limsup_{k\to\infty}\n{T_k}^2
 &\le\limsup_{k\to\infty}\big(\n{T_kP^{(m)}}^2+\n{T_k(I-P^{(m)})}^2\big)\\
 &\le\tfrac43(1-2^{-c_m(z)})\xrightarrow[m\to\infty]{}0 .
\end{align*}
Since $K^*K\le C^2$ and $P_s,C$ are self-adjoint,
\begin{equation}\label{small}
 s_k\n{KP_{s_k}}\le s_k\n{CP_{s_k}}=s_k\n{P_{s_k}C}\longrightarrow0 .
\end{equation}

\section{A positive Fredholm index}

For an injective $R\ge0$ and $\alpha>0$, let $R^{-\alpha}$ denote the
inverse of $R^\alpha$ on its dense range. We use the convention
$\ind W=\dim\ker W-\dim\ker W^*$ for a Fredholm operator $W$.

To define the negative powers of $R_z$, observe that
\[
 R_z h=0\ \Longrightarrow\ Z_z h=0,\quad
 \n{Kh}\le\n{Ch}\le\n{R_z h}=0
 \ \Longrightarrow\ (A-zI)h=Z_z h-Kh=0 .
\]
Thus $\ker R_z=\{0\}$ for every $z$ because $\sigma_p(A)=\varnothing$.

Let $G$ be the set of $z\ne0$ with $0<g(z)<\infty$ where
Lemma~\ref{growth} holds. We exclude zero for the estimate of $K^*$
in Lemma~\ref{pert}. This measurable set has positive area, and
\eqref{mass} and \eqref{ratios} give, for $z\in G$,
\[
 \sum_{j\ge1}a_j(z)=2g(z)>0,\qquad
 c_m(z)=\sum_{j>m}a_j(z)\downarrow0 .
\]

To choose a common exponent on a set of positive area, consider
$J_k=2^\delta D_k$ with $0<\delta<1$. By \eqref{tri} and \eqref{tail},
\[
 2^\delta d_{j,k}\longrightarrow2^{\delta-a_j(z)/2},\qquad
 \n{J_kv}\ge 2^\delta\sqrt{q_{m,k}}\,\n v\quad(v\in F_{m,k}),\qquad
 2^\delta\sqrt{q_{m,k}}\longrightarrow2^{\delta-c_m(z)/2}.
\]
In the recurrence of Lemma~\ref{seq}, a diagonal limit below one
allows a forward estimate, and a limit above one a backward estimate.
We need a backward estimate on $F_{m,k}$ and at least one diagonal
limit below one for the index argument in Proposition~\ref{fred}.

Fix $z\in G$. Choose $i$ with $a_i(z)>0$, then $m\ge i$ with
$c_m(z)<a_i(z)$. Choose
\[
  2\delta\in\big((c_m(z),a_i(z))\cap\mathbb Q\big)
                 \setminus\{a_1(z),\ldots,a_m(z)\}.
\]
Since $a_i(z)\le2$, we have $0<\delta<1$ and
\begin{equation}\label{gap}
 c_m(z)<2\delta<\max_{1\le j\le m}a_j(z),\qquad
 2\delta\ne a_j(z)\quad(1\le j\le m).
\end{equation}

For $m\ge1$ and $\delta\in\mathbb Q\cap(0,1)$, let $G_{m,\delta}$
be the set of $z\in G$ satisfying \eqref{gap}. These measurable sets
form a countable cover of $G$. Fix a pair $(m,\delta)$ for which
$G_{m,\delta}$ has positive area. By inner regularity, it contains
a compact set $E$ of positive area. Since $0\notin E$,
$\min_{z\in E}|z|>0$.

Fix $z\in E$ for the rest of this section and omit $z$ from the
notation where convenient. Constants may depend on $z$ unless stated
otherwise. Let $\Pi_{m,k}$ denote the orthogonal projection onto $E_{m,k}$.

\begin{lem}\label{seq}
There is an integer $N_0$ such that, for $M>N\ge N_0$ and $v_N,\ldots,v_M\in H$,
\begin{equation}\label{estimate}
 \sum_{k=N}^M\n{v_k}^2\lesssim
 \n{\Pi_{m,N}v_N}^2+\n{v_M}^2+\sum_{k=N}^{M-1}\n{v_{k+1}-J_kv_k}^2,
\end{equation}
with a constant independent of $N,M$ and the vectors.
\end{lem}
\begin{proof}
The limits above and \eqref{gap} allow us to choose $0<\theta<1$
and $N_0$ such that, for $k\ge N_0$,
\[
 2^\delta d_{j,k}
 \begin{cases}
 \le\theta & (a_j>2\delta),\\
 \ge\theta^{-1} & (a_j<2\delta)
 \end{cases}
 \quad(1\le j\le m),\qquad
 \n{J_kb}\ge\theta^{-1}\n b\quad(b\in F_{m,k}).
\]
Put $w_k=v_{k+1}-J_kv_k$ for $N\le k<M$. For $N\le k\le M$ set
\[
 x_{j,k}=|\ip{v_k}{f_{j,k}}|\quad(1\le j\le m),\qquad
 x_{m+1,k}=\n{(I-\Pi_{m,k})v_k}.
\]
For $1\le j\le m+1$ and $N\le k<M$ put
$e_{j,k}=\n{w_k}+2^\delta\sum_{\ell<j}x_{\ell,k}$.
For $j\le m$, triangularity in \eqref{tri} gives
\begin{align*}
 &\ip{v_{k+1}}{f_{j,k+1}}-2^\delta d_{j,k}\ip{v_k}{f_{j,k}}\\
 &\qquad=\ip{w_k}{f_{j,k+1}}
    +\sum_{\ell<j}\ip{v_k}{f_{\ell,k}}\ip{J_kf_{\ell,k}}{f_{j,k+1}} .
\end{align*}
The reverse triangle inequality and $\n{J_k}\le2^\delta$ yield
\[
 |x_{j,k+1}-2^\delta d_{j,k}x_{j,k}|\le e_{j,k}.
\]
Since $J_k F_{m,k}\subseteq F_{m,k+1}$, projecting the recurrence gives
\[
 J_k(I-\Pi_{m,k})v_k
 =(I-\Pi_{m,k+1})(v_{k+1}-w_k-J_k\Pi_{m,k}v_k).
\]
The lower bound on $F_{m,k}$ now yields
\[
 \theta^{-1}x_{m+1,k}\le\n{J_k(I-\Pi_{m,k})v_k}
 \le x_{m+1,k+1}+\n{w_k}+2^\delta\n{\Pi_{m,k}v_k}
 \le x_{m+1,k+1}+e_{m+1,k}.
\]
It follows that for $N\le k<M$,
\[
 \begin{cases}
 x_{j,k+1}\le\theta x_{j,k}+e_{j,k} &\text{if } j\le m \text{ and }a_j>2\delta,\\
 x_{j,k}\le\theta x_{j,k+1}+e_{j,k} &\text{otherwise}.
 \end{cases}
\]
Put
$X_j=(\sum_{k=N}^M x_{j,k}^2)^{1/2}$ and
$D=(\sum_{k=N}^{M-1}\n{w_k}^2)^{1/2}$.
Taking Euclidean norms and adding the missing endpoint gives
\[
 X_j\le\theta X_j+D+2^\delta\sum_{\ell<j}X_\ell+
 \begin{cases}
 x_{j,N}&\text{in the first case},\\
 x_{j,M}&\text{in the second case}.
 \end{cases}
\]
Put $B=\n{\Pi_{m,N}v_N}+\n{v_M}+D$ and $U_j=\sum_{\ell=1}^j X_\ell$.
In the first case $j\le m$, so $x_{j,N}\le\n{\Pi_{m,N}v_N}$.
In the second, $x_{j,M}\le\n{v_M}$. Hence $U_0=0$ and
\[
 (1-\theta)X_j\le B+2^\delta U_{j-1},\qquad
 U_j\le\left(1+\frac{2^\delta}{1-\theta}\right)U_{j-1}+\frac B{1-\theta}.
\]
Iterating $m+1$ times gives
\[
 \left(\sum_{k=N}^M\n{v_k}^2\right)^{1/2}
 =\left(\sum_{j=1}^{m+1}X_j^2\right)^{1/2}\le U_{m+1}\lesssim B ,
\]
with a constant depending only on $m,\theta,\delta$.
\end{proof}

Set $t=1-\delta$. We apply Lemma~\ref{seq} to compare $\n{R^th}$ and
$\n{R_*^th}$ up to a finite-rank term.

\begin{prop}\label{fred}
For every $z\in E$, the operator $W(z)$ defined on $\range{R_z^t}$ by
\[
              W(z)R_z^t h=R_z^{-\delta}Z_z^*h\qquad(h\in H)
\]
extends to a surjective Fredholm operator of positive index.
\end{prop}

\begin{proof}
Write $W=W(z)$. In the polar decomposition $Z=UR$, the operator $U$
is an isometry because $\ker R=\{0\}$
\cite[remark following Theorem~12.35]{Rudin}. Thus $U^*U=I$ and
\[
 Z^*h=R^\delta R^t U^*h\in\range{R^\delta},\qquad
 R_*^2=UR^2U^*,\qquad R_*^t=UR^tU^* .
\]
The last identity follows by spectral calculus on $\range U$, with
both sides zero on $\ker U^*$. Hence
\begin{equation}\label{polar}
 WR^th=R^tU^*h,\qquad \n{WR^th}=\n{R_*^th},\qquad WR^tUh=R^th .
\end{equation}
In particular, $W$ maps $\range{R^t}$ onto itself.

Fix $N=N_0$ as in Lemma~\ref{seq}. To compare the two powers of
$R$ and $R_*$ we use
\begin{equation}\label{dyadic}
 \sum_{k\ge N}s_k^{2t}\frac{x^2}{x^2+s_k^2}\asymp x^{2t}
 \qquad(0\le x\le\n R).
\end{equation}
For $0<x\le s_N$, choose $\ell\ge N$ with $s_{\ell+1}=s_\ell/2<x\le s_\ell$.
Splitting the sum at $\ell$ and summing the two geometric series gives
\begin{align*}
 \sum_{k=N}^\ell s_k^{2t}\frac{x^2}{x^2+s_k^2}
 &\asymp x^2\sum_{k=N}^\ell s_k^{-2\delta}
 \asymp x^2s_\ell^{-2\delta}\asymp x^{2t},\\
 \sum_{k>\ell}s_k^{2t}\frac{x^2}{x^2+s_k^2}
 &\asymp\sum_{k>\ell}s_k^{2t}\asymp s_{\ell+1}^{2t}\asymp x^{2t}.
\end{align*}
For $s_N<x\le\n R$, the sum is comparable to $s_N^{2t}$, hence to $x^{2t}$
since $N$ is fixed. Both sides vanish at zero.

For $s=s_k$, the difference of the summands in \eqref{dyadic}
for $R$ and $R_*$ is a square. Indeed, \eqref{res} gives
\begin{align*}
 s^{2t}\big(\n{RP_s^{1/2}h}^2-\n{R_*Q_s^{1/2}h}^2\big)
 &=s^{2t}\ip{(R^2P_s-R_*^2Q_s)h}h\\
 &=s^{2+2t}\ip{(Q_s-P_s)h}h\\
 &=s^{2+2t}\ip{Q_sCL_k^{-1}CQ_sh}h\\
 &=\n{s^{1+t}L_k^{-1/2}CQ_sh}^2 .
\end{align*}
Put $v_k(h)=s^{1+t}L_k^{-1/2}CQ_sh$. The identity gives
$\n{v_k(h)}\le s_k^t\n h$. Summing over $k\ge N$ and using the spectral
theorem with \eqref{dyadic}, we obtain
\begin{equation}\label{comparison}
 \n{R^th}^2\asymp \n{R_*^th}^2+\sum_{k\ge N}\n{v_k(h)}^2 .
\end{equation}
To account for the initial term in \eqref{estimate}, set $F(R^th)=\Pi_{m,N}v_N(h)$.
By \eqref{polar} and \eqref{comparison}, $W$ and $F$ extend to bounded
operators on $H$, and $\rank F\le m$.

For $r=s/2$, the factor $4=s^2/r^2$ cancels the scalar terms in
\[
 Q_r-4Q_s
 =Q_r\big[(R_*^2+s^2I)-4(R_*^2+r^2I)\big]Q_s=-3Q_rR_*^2Q_s .
\]
Now $4r^{1+t}=2^\delta s^{1+t}$ and $D_kL_k^{-1/2}=L_{k+1}^{-1/2}$.
This gives the recurrence with $J_k=2^\delta D_k$,
\[
 v_{k+1}(h)-J_kv_k(h)
 =r^{1+t}L_{k+1}^{-1/2}C(Q_r-4Q_s)h
 =-3v_{k+1}(R_*^2Q_sh).
\]
The bounds $\n{v_{k+1}(u)}\le r^t\n u$ and $0\le R_*^2Q_s\le I$ give
\[
 \n{v_{k+1}(h)-J_kv_k(h)}^2
 \le 9r^{2t}\n{R_*^2Q_sh}^2
 \le 9s^{2t}\n{R_*Q_s^{1/2}h}^2 .
\]
By \eqref{dyadic}, the sum over $k\ge N$ is bounded by a constant times $\n{R_*^th}^2$.
Since $v_M(h)\to0$, we can let $M\to\infty$ in \eqref{estimate}. Together with
\eqref{comparison} this gives
\[
 \n{R^th}^2\lesssim\n{R_*^th}^2+\sum_{k\ge N}\n{v_k(h)}^2
 \lesssim\n{R_*^th}^2+\n{FR^th}^2 .
\]
By \eqref{polar} and density,
\[
                    \n y^2\lesssim\n{Wy}^2+\n{Fy}^2\qquad(y\in H).
\]
It follows that $F$ is injective on $\ker W$ and $W$ is bounded below
on $\ker F$. Thus $\dim\ker W\le\rank F\le m$ and $W(\ker F)$ is closed.
Moreover,
\[
 \range W=W(\ker F)+W((\ker F)^\perp),\qquad
 \dim W((\ker F)^\perp)\le\rank F\le m .
\]
This sum is closed and contains $\range{R^t}$ by \eqref{polar}, so
$\range W=H$.

Suppose that $W$ is injective. Then $W^{-1}$ is bounded, so \eqref{polar} gives
\[
 \n{Ch}\le\n{Rh}\le\n R^\delta\n{R^th}\lesssim\n{R_*^th}.
\]
Taking $h=Q_s^{1/2}u$ with $s=s_k$, we obtain
\[
 \n{L_k-I}=\n{CQ_s^{1/2}}^2
 \lesssim\n{R_*^tQ_s^{1/2}}^2
 \le\sup_{x\ge0}\frac{x^{2t}}{x^2+s^2}\le s^{-2\delta}.
\]
Choose $i\le m$ with $a_i>2\delta$ by \eqref{gap}. For
$b_k=s_k^{2\delta}r_{i,k}^2$, the last estimate and \eqref{gram} give
\[
 0<b_k\le s_k^{2\delta}\n{L_k}\lesssim1 .
\]
But \eqref{ratios} implies
\[
 \frac{b_{k+1}}{b_k}
 =2^{-2\delta}\frac{r_{i,k+1}^2}{r_{i,k}^2}
 \longrightarrow2^{a_i-2\delta}>1 ,
\]
contradicting boundedness. We conclude that $1\le\ind W=\dim\ker W\le m$.
\end{proof}

\begin{lem}\label{pert}
For every $z\in E$, the operator $R_z^{-\delta}(A-zI)^*R_z^{-t}$
on $\range{R_z^t}$ has a Fredholm extension $W_A(z)$ of positive index.
\end{lem}

\begin{proof}
Write $W=W(z)$. As $(A-zI)^*=Z^*-K^*$, it suffices to construct
a compact operator $J=J(z)$ satisfying
\begin{equation}\label{factor}
                         R^\delta J R^t=K^* .
\end{equation}
We first estimate $K$ and $K^*$ in terms of $R$. By \eqref{pair},
$\n{Kh}\le\n{Ch}\le\n{Rh}$. Also, $K^*A=-A^*K$ gives
\[
 zK^*=K^*S-K^*Z=(K^*-A^*)K-K^*Z .
\]
Consequently,
\[
 |z|\n{K^*h}\le(\n K+\n A)\n{Kh}+\n K\n{Zh}
 \le(\n A+2\n K)\n{Rh}.
\]
This gives the uniform bound
\begin{equation}\label{key}
 \n{K^*h}\le c\n{R_z h}\qquad(z\in E),\qquad
 c=\frac{\n A+2\n K}{\min_{w\in E}|w|}.
\end{equation}

We apply negative powers of $R$ on spectral subspaces where $R$ is
bounded below. For $k\in\mathbb Z$ put
\[
 s_k=2^{-k},\qquad \Lambda_k=\one_{(s_{k+1},s_k]}(R).
\]
Since $\ker R=\{0\}$, the $\Lambda_k$ sum strongly to $I$. They vanish
for all sufficiently negative $k$, and
\[
 \n{R^{-a}\Lambda_k}\le(2/s_k)^a\quad(a>0),\qquad
 \n{K\Lambda_k}\le s_k,\qquad \n{K^*\Lambda_k}\le c s_k .
\]
At the fixed point $z$, \eqref{small} improves the estimate for $K$ to
\[
 \n{K\Lambda_k}
 =\n{KP_{s_k}(R^2+s_k^2I)\Lambda_k}
 \le 2s_k^2\n{KP_{s_k}}=o(s_k)\qquad(k\to\infty).
\]

Equation~\eqref{factor} now determines the $(i,j)$ block of $J$.
Set
\[
 B_{ij}=(R^{-\delta}\Lambda_i)K^*(R^{-t}\Lambda_j).
\]
Each block is compact since $K$ is compact. We group the blocks by $i-j$.
Put $\beta=\min\{t,\delta\}>0$. Since $\n{\Lambda_i K^*}=\n{K\Lambda_i}$
and $t+\delta=1$, we have
\begin{align*}
 \n{B_{ij}}
 &\le 2s_i^{-\delta}s_j^{-t}\min\{\n{K\Lambda_i},\n{K^*\Lambda_j}\}\\
 &\le 2\min\{(s_i/s_j)^t,c(s_j/s_i)^\delta\}
 \lesssim 2^{-\beta|i-j|}.
\end{align*}
Fix $d\in\mathbb Z$. Along the diagonal $i=j+d$ we have
$s_i/s_j=2^{-d}$. The first inequality gives
\[
 \n{B_{j+d,j}}\le 2^{1-td}\frac{\n{K\Lambda_{j+d}}}{s_{j+d}}
 \longrightarrow0\qquad(j\to\infty).
\]
Each $B_{j+d,j}$ maps $\Lambda_j H$ into $\Lambda_{j+d}H$ and vanishes
on $(\Lambda_j H)^\perp$. By orthogonality,
\[
 \left\|\sum_{j=p}^q B_{j+d,j}h\right\|^2
 =\sum_{j=p}^q\n{B_{j+d,j}\Lambda_j h}^2
 \le \max_{p\le j\le q}\n{B_{j+d,j}}^2\,\n h^2 .
\]
Thus the series $\sum_{j\in\mathbb Z}B_{j+d,j}$ converges in norm to a
compact operator $B^{(d)}$ with $\n{B^{(d)}}\lesssim 2^{-\beta|d|}$.
It follows that $J=\sum_{d\in\mathbb Z}B^{(d)}$ is a norm limit of
compact operators and hence compact. By construction,
\[
 \Lambda_i R^\delta J R^t\Lambda_j=R^\delta B_{ij}R^t
 =\Lambda_i K^*\Lambda_j .
\]
With $P_n=\sum_{|i|\le n}\Lambda_i$, this gives
\[
 P_n(R^\delta J R^t-K^*)P_n=0,\qquad P_n\longrightarrow I\quad\text{strongly}.
\]
We obtain \eqref{factor} and, by \eqref{polar},
\[
 R^\delta(W-J)R^th=Z^*h-K^*h=(A-zI)^*h .
\]
In particular, $(A-zI)^*h\in\range{R^\delta}$. Since $R^\delta$ is
injective, $W_A(z)=W-J$ is the desired extension. By
Proposition~\ref{fred} and stability of the Fredholm index under compact
perturbations \cite[Ch.~IV, Theorem~5.26]{Kato},
\[
 \dim\ker W_A(z)\ge\ind W_A(z)=\ind W>0 .\qedhere
\]
\end{proof}

\section{A compact intertwining operator}

For $\varphi\in L^\infty(E,\mu)$, let $M_\varphi$ denote multiplication
by $\varphi$ on $L^2(E,\mu)$.

\begin{lem}\label{construction}
After restricting $E$ to a compact subset of positive area, we can find
a holomorphic function $\psi$ with $f(\psi(z))=z$ near $E$, a compact
operator $Y:H\to L^2(E,\mu)$ and a vector $x\in H$ such that
\begin{equation}\label{intertwine}
        YA=M_zY,\qquad YT=M_\psi Y,\qquad Yx=1 .
\end{equation}
\end{lem}

\begin{proof}
Write $L^2=L^2(E,\mu)$ and $A_z=A-zI$. By Lemma~\ref{pert} and the
injectivity of $R_z$,
\[
 B_z:=R_z^\delta W_A(z),\qquad A_z^*=B_zR_z^t,\qquad
 \ker B_z=\ker W_A(z)\ne\{0\}.
\]
If some $z\in E$ lay outside $\sigma(A)$, we would have
\[
 \n{R_z^th}\le\n{R_z^t}\,\n{(A_z^*)^{-1}}\,\n{B_zR_z^th}\qquad(h\in H).
\]
Since $\range{R_z^t}$ is dense, $B_z$ would be bounded below, contrary
to $\ker B_z\ne\{0\}$. The spectral mapping theorem
\cite[Theorem~10.28(b)]{Rudin} now gives
\[
 E\subseteq\sigma(A)=f(\sigma(T)).
\]

Using \eqref{key} and $t+\delta=1$, we get
\[
 \n{B_zR_z^t h}=\n{A_z^*h}
 \le\n{Z_z^*h}+\n{K^*h}\le(1+c)\n{R_z^\delta R_z^t h}.
\]
It follows by density that $\n{B_z u}\le(1+c)\n{R_z^\delta u}$ for all $u\in H$.

The injectivity of $A_z^*$ gives $\ker B_z\cap\range{R_z^t}=\{0\}$.
For $b\in\ker B_z$ we approximate $b$ by vectors in $\range{R_z^t}$.
Indeed, the spectral theorem and $\ker R_z=\{0\}$ give
\[
 R_z(R_z+sI)^{-1}b\longrightarrow b\quad(s\downarrow0),\qquad
 \range{R_z}\subseteq\range{R_z^t}.
\]
This leads to
\[
 G_s(z)=R_z^{-t}\big[R_z(R_z+sI)^{-1}\big]
       =R_z^\delta(R_z+sI)^{-1}\qquad(s>0).
\]
Using $r^\delta/(r+s)\le s^{-t}$ for $r\ge0$ and $t+\delta=1$, we get
\[
 \n{G_s(z)}\le s^{-t},\qquad
 R_zG_s(z)=R_z^\delta-sG_s(z),\qquad
 R_z^tG_s(z)=I-s(R_z+sI)^{-1}.
\]
In particular, $A_z^*G_s(z)-B_z=-sB_z(R_z+sI)^{-1}$, whence
\begin{equation}\label{regular}
 \n{A_z^*G_s(z)-B_z}\le(1+c)s\n{G_s(z)}\le(1+c)s^\delta .
\end{equation}

For fixed $s>0$, $z\mapsto A_z^*G_s(z)$ is norm continuous by continuous
functional calculus. The convergence in \eqref{regular} is uniform on
$E$, so $z\mapsto B_z$ is norm continuous. For each $u\in H$, the
spectral theorem gives
\[
 P(z)u:=\one_{\{0\}}(B_z^*B_z)u
       =\lim_{n\to\infty}(I+nB_z^*B_z)^{-1}u .
\]
Thus $P(z)$ projects onto $\ker B_z$ and $z\mapsto P(z)u$ is measurable.
As $P(z)\ne0$,
\[
 E=\bigcup_{i\ge1}\{z\in E:P(z)e_i\ne0\}.
\]
Choose $i$ for which $\xi(z)=P(z)e_i$ is nonzero on a set of positive
area. For $k\ge1$ put
\[
 y_k(z)=G_{s_k}(z)\xi(z),\qquad (X_kh)(z)=\ip h{y_k(z)} .
\]
Using $\n{\xi(z)}\le1$, $B_z\xi(z)=0$ and \eqref{regular}, we obtain
\begin{equation}\label{row}
 \n{y_k(z)}\le s_k^{-t},\qquad
 R_z y_k(z)=R_z^\delta\xi(z)-s_k y_k(z),\qquad
 \n{A_z^*y_k(z)}\le(1+c)s_k^\delta .
\end{equation}
By Parseval's identity,
\[
 \n{X_k}_2^2=\int_E\n{y_k(z)}^2\dm(z)\le s_k^{-2t}\mu(E),\qquad
 \n{X_k A-M_zX_k}_2^2=\int_E\n{A_z^*y_k(z)}^2\dm(z)\longrightarrow0 .
\]

We next prove that $(X_k)$ converges in operator norm. Fix $k$ and put
\[
 s=s_k,\qquad V=X_{k+1}-X_k,\qquad v_z=y_{k+1}(z)-y_k(z).
\]
By \eqref{row}, $R_z v_z=s y_k(z)-(s/2)y_{k+1}(z)$. Hence
\[
 s\n{v_z}\le(1+2^t)s^\delta,\qquad
 \n{Z_z^*v_z}\le\n{Z_zv_z}=\n{R_zv_z}\le2s^\delta .
\]
For fixed $k$, the field $v_z$ is measurable and bounded. If
$b\in L^2$ and $\n b_{L^2}=1$, Fubini's theorem gives
\[
 V^*b=\int_E b(w)v_w\dm(w),\qquad
 \n{V^*b}^2=\iint_{E\times E} b(w)\overline{b(z)}
                          \ip{v_w}{v_z}\dm(w)\dm(z).
\]
Since $Z_z-Z_w=(w-z)I$,
\begin{align*}
 (w-z)\ip{v_w}{v_z}
 &=\ip{v_w}{Z_z^*v_z}-\ip{Z_wv_w}{v_z},\\
 (s+|w-z|)|\ip{v_w}{v_z}|
 &\le|\ip{v_w}{s v_z}|+|\ip{v_w}{Z_z^*v_z}|+|\ip{Z_wv_w}{v_z}|.
\end{align*}
After division by $s+|w-z|$, interchange $z,w$ in the last integral
and use $|\ip{Z_zv_z}{v_w}|=|\ip{v_w}{Z_zv_z}|$. This bounds
$\n{V^*b}^2$ by the sum of three integrals of the form
\[
 I(u)=\iint_{E\times E}
 \frac{|b(w)b(z)|\,|\ip{v_w}{u_z}|}{s+|w-z|}\dm(w)\dm(z),
 \qquad u_z=s v_z,\ Z_z^*v_z\ \text{or}\ Z_zv_z .
\]
For $d=\operatorname{diam}E$ and $w\in E$,
\[
 \int_E\frac{\dm(z)}{(s+|w-z|)^2}
 \le\int_0^d\frac{2r\dd r}{s^2+r^2}
 =\log(1+d^2/s^2).
\]
For fixed $z$,
\[
 \int_E|\ip{v_w}{u_z}|^2\dm(w)=\n{Vu_z}_{L^2}^2
 \le\n V^2\n{u_z}^2 .
\]
Cauchy--Schwarz on $E\times E$ now gives
\begin{align*}
 I(u)^2
 &\le\left(\int_E |b(z)|^2\n{Vu_z}_{L^2}^2\dm(z)\right)
      \left(\int_E |b(w)|^2\int_E\frac{\dm(z)}{(s+|w-z|)^2}\dm(w)\right)\\
 &\le\n V^2\,\sup_{z\in E}\n{u_z}^2\log(1+d^2/s^2)
 \lesssim s^{2\delta}\n V^2(1+k).
\end{align*}
Here $\sup_z\n{u_z}\lesssim s^\delta$ and $s=2^{-k}$. Summing the
three bounds and taking the supremum over unit vectors $b$ gives
\[
 \n V^2\lesssim s^\delta\sqrt{1+k}\,\n V,\qquad
 \n{X_{k+1}-X_k}\lesssim 2^{-k\delta}\sqrt{1+k}.
\]
The bound is summable, so the Hilbert--Schmidt operators $X_k$ converge
in operator norm to a compact operator $X$. We have $XA=M_zX$ because
$\n{X_kA-M_zX_k}\le\n{X_kA-M_zX_k}_2\to0$.

To see that $X\ne0$, use $R_z^2=Z_zZ_z^*+C^2$ and $Z_z^*=A_z^*+K^*$.
Parseval's identity gives
\[
 \int_E\n{R_z y_k(z)}^2\dm(z)
 =\n{X_k A-M_zX_k+X_k K}_2^2+\n{X_k C}_2^2 .
\]
By \eqref{row} and the ideal property,
\begin{align*}
 \sup_{z\in E}\n{R_z y_k(z)-R_z^\delta\xi(z)}
 &\le s_k^{1-t}=s_k^\delta\longrightarrow0,\\
 \n{(X_k-X)K}_2+\n{(X_k-X)C}_2
 &\le\n{X_k-X}(\n K_2+\n C_2)\longrightarrow0 .
\end{align*}
Letting $k\to\infty$ gives
\[
 \n{XK}_2^2+\n{XC}_2^2
 =\int_E\n{R_z^\delta\xi(z)}^2\dm(z)>0 .
\]
Indeed, $R_z$ is injective and $\xi$ is nonzero on a set of positive area.

To pass from $A$ to $T$, choose $h_*$ with $Xh_*\ne0$ and put
$d\nu_*=|Xh_*|^2\dm$ on $E$. Since $f|_\Omega$ is nonconstant, the set
of critical values
\[
 \mathcal V=f\big(\{\lambda\in\sigma(T):f'(\lambda)=0\}\big)
\]
is finite. The measure $\nu_*$ has no atoms, so we may choose
$w_0\in\operatorname{supp}\nu_*\setminus\mathcal V$. In particular,
\[
 w_0\in E\subseteq f(\sigma(T)),\qquad
 \int_{E\cap B(w_0,r)}|Xh_*|^2\dm>0\qquad(r>0).
\]
The roots $\lambda_1,\ldots,\lambda_\ell$ of $f-w_0$ in $\sigma(T)$
are simple, with $1\le\ell<\infty$. Choose disjoint open neighborhoods
$O_j\subset\Omega$ of $\lambda_j$ on which $f$ is one-to-one. The set
$K_0=\sigma(T)\setminus\bigcup_j O_j$ is compact and $w_0\notin f(K_0)$.
Choose a disk $D$ about $w_0$ with
\[
 D\subseteq\bigcap_j f(O_j),\qquad D\cap f(K_0)=\varnothing ,
 \qquad \psi_j=(f|_{O_j})^{-1}\ \text{on }D .
\]
Replace $E$ by $E\cap\overline{B(w_0,r)}$ with $\overline{B(w_0,r)}\subset D$
and restrict the images of $X_k$ and $X$ accordingly. We still have
$\mu(E)>0$ and $Xh_*\ne0$.

Starting with $Y_0=X$ and $Y_{0,k}=X_k$, put
\[
 Y_j=Y_{j-1}T-M_{\psi_j}Y_{j-1},\qquad
 Y_{j,k}=Y_{j-1,k}T-M_{\psi_j}Y_{j-1,k}
 \quad(1\le j\le\ell).
\]
Each $Y_j$ is compact. The commutation relation $AT=TA$ gives
\[
 Y_jA=M_zY_{j-1}T-M_{\psi_j}M_zY_{j-1}=M_zY_j
\]
by induction. Iterating the norm estimate for the difference yields
\[
 \n{Y_{j,k}-Y_j}
 \le\left(\prod_{i=1}^j(\n T+\max_E|\psi_i|)\right)\n{X_k-X}
 \longrightarrow0 .
\]
Fix $h\in H$. For the representatives defined by $X_k$ we have
\[
 (Y_{\ell,k}h)(z)=\ip{p_z(T)h}{y_k(z)},\qquad
 p_z(\lambda)=\prod_{j=1}^{\ell}(\lambda-\psi_j(z)).
\]
For each $z\in E$, every zero of $f-z$ in $\sigma(T)$ is simple and
equals $\psi_j(z)$ for some $j$. Thus $q_z=p_z/(f-z)$ extends
holomorphically to a neighborhood of $\sigma(T)$. By the functional calculus,
$p_z(T)=A_zq_z(T)$, and \eqref{row} gives
\[
 |(Y_{\ell,k}h)(z)|=|\ip{q_z(T)h}{A_z^*y_k(z)}|
 \le (1+c)s_k^\delta\n{q_z(T)h}\longrightarrow0 .
\]
For any representative of $Y_\ell h$, Fatou's lemma gives
\[
 \n{Y_\ell h}_{L^2}^2
 \le\liminf_{k\to\infty}\n{Y_\ell h-Y_{\ell,k}h}_{L^2}^2=0 .
\]
It follows that $Y_\ell=0$.

Let $j$ be the least index with $Y_j=0$. Then $Y=Y_{j-1}\ne0$ and
$\psi=\psi_j$ satisfy $YA=M_zY$ and $YT=M_\psi Y$. Choose $x$ with
$Yx\ne0$. For some $\eps>0$, the set $\{|Yx|\ge\eps\}$ contains a
compact set $F$ of positive area. On $F$ replace $Y$ by
\[
 h\longmapsto \frac{(Yh)|_F}{(Yx)|_F}.
\]
Restriction and bounded multiplication preserve compactness and the two
intertwining relations. The new operator maps $x$ to $1$.
\end{proof}

\section{Construction of an invariant subspace}

Fix $E,\psi,Y,x$ as in Lemma~\ref{construction}. Throughout this section
the measures $\nu$ on $E$ are finite positive Borel measures with
$d\nu/d\mu\in L^\infty(E,\mu)\subseteq L^2(E,\mu)$. The bound on the
density may depend on $\nu$. We use Borel representatives for the
functions in $L^2(E,\mu)$. Put
\[
 y_\nu=Y^*\left(\frac{d\nu}{d\mu}\right),\qquad
 \Ls(\nu)=\sup_{\n h\le1}\int_E|Yh|\dd\nu,\qquad
 \nu_F=\frac{\nu|_F}{\nu(F)}\quad\text{if }\nu(F)>0 .
\]
By duality and Cauchy--Schwarz,
\[
 \ip h{y_\nu}=\int_E Yh\dd\nu,\qquad
 \n{y_\nu}\le\Ls(\nu)\le\n Y\left\|\frac{d\nu}{d\mu}\right\|_{L^2(E,\mu)}.
\]
By \eqref{intertwine}, $Yp(T)h=(p\circ\psi)Yh$. Thus for every probability measure $\nu$,
\[
 \ip{x}{y_\nu}=1,\qquad
 |\ip{p(T)h}{y_\nu}|=\left|\int_E(p\circ\psi)Yh\dd\nu\right|
 \le \sup_E|p\circ\psi|\int_E|Yh|\dd\nu .
\]
For a fixed probability measure $\omega$ and $a>0$,
\[
 \int_E|1-a^{-1}Yv|\dd\omega\ge1-\frac{\Ls(\omega)\n v}{a}.
\]
The lower bound tends to $1$ if $\n v=O(\sqrt a)$ and $a\to\infty$.
To obtain a uniform decrease we let the measure vary with $v$ while
keeping its mean equal to $\omega$.

All random variables below take finitely many values. For a random
measure $\gamma$, $\E\gamma=\omega$ means
$\E[\gamma(D)]=\omega(D)$ for every Borel set $D\subseteq E$. In
particular, $\E\int_E g\dd\gamma=\int_E g\dd\omega$ for each fixed
nonnegative Borel function $g$.

\begin{lem}\label{local}
There are absolute constants $C_0\ge1$ and $0<\eta<1$ with the
following property. For every probability measure $\omega$ and every
$a\ge\Ls(\omega)^2$, there is a random pair $(\gamma,v)$, where
$\gamma$ is a probability measure and $v\in H$, such that
\begin{align}
 \E\gamma&=\omega,\qquad \n{y_\gamma}^2+\n v^2\le C_0a,\label{law}\\
 \E\int_E |1-a^{-1}Yv|\dd\gamma&\le1-\eta .\label{gain}
\end{align}
\end{lem}

\begin{proof}
Put $s=\sqrt a$. Since $Yx=1$, we have $s\ge\Ls(\omega)\ge1/\n x$.
We first find a finite partition $Q_1,\ldots,Q_m$ of $E$ such that,
for every probability measure $\nu$,
\begin{equation}\label{cells}
 \nu(Q_i)=1\ \text{for some }i\quad\Longrightarrow\quad\Ls(\nu)>2s .
\end{equation}
Fix $z_0\in E$. The range of $A-z_0I$ is dense because
$\ker(A^*-\bar z_0I)=\{0\}$. Choose $h\in H$ and then $r>0$ so that
\[
 \n{x-(A-z_0I)h}+r\n h<\frac1{2s}.
\]
If $\nu$ is a probability measure carried by $E\cap B(z_0,r)$, then
$1=Y(x-(A-z_0I)h)+(z-z_0)Yh$ gives
\[
 1\le\int_E|Y(x-(A-z_0I)h)|\dd\nu+r\int_E|Yh|\dd\nu
 \le\Ls(\nu)\big(\n{x-(A-z_0I)h}+r\n h\big)<\frac{\Ls(\nu)}{2s} .
\]
Take a finite subcover and make the sets disjoint by subtracting
earlier disks. This gives \eqref{cells}.

Let $P\subseteq E$ with $\omega(P)>1/2$. We shall find a subset
$F\subseteq P$ and a unit vector $u$ such that
\begin{equation}\label{level}
 \omega(F)\ge4^{-m}\omega(P),\qquad
 \Ls(\omega_F)\le2s,\qquad
 \omega_F\{|Yu|\ge s/32\}\ge1/2 .
\end{equation}
Start with $F=P$, so $\Ls(\omega_F)\le\Ls(\omega)/\omega(P)\le2s$.
At each step put $\nu=\omega_F$ and choose a unit vector $u$ with
\[
 \int_F |Yu|\dd\nu\ge\Ls(\nu)-s/32 .
\]
Let $B_{\rm low}=\{z\in F:|(Yu)(z)|<s/32\}$.
If $\nu(B_{\rm low})\le1/2$, stop. Otherwise,
\[
 \int_{F\setminus B_{\rm low}}|Yu|\dd\nu
 \ge\Ls(\nu)-s/32-(s/32)\nu(B_{\rm low})\ge\Ls(\nu)-s/16 .
\]
For $\n h\le1$ and $\tau>0$,
\[
 \tfrac12\big(|Y(u+\tau h)|+|Y(u-\tau h)|\big)
 \ge\max\{|Yu|,\tau|Yh|\}\qquad\nu\text{-almost everywhere}.
\]
Integrating and using the parallelogram identity, we get
\begin{align*}
 \int_{F\setminus B_{\rm low}}|Yu|\dd\nu+\tau\int_{B_{\rm low}}|Yh|\dd\nu
 &\le \tfrac12\int_F\big(|Y(u+\tau h)|+|Y(u-\tau h)|\big)\dd\nu\\
 &\le \tfrac12\Ls(\nu)\big(\n{u+\tau h}+\n{u-\tau h}\big)\\
 &\le\Ls(\nu)\sqrt{1+\tau^2}\le\Ls(\nu)+s\tau^2 .
\end{align*}
Subtracting the lower bound on $F\setminus B_{\rm low}$ and taking
the supremum over $\n h\le1$ gives
\[
 \Ls(\nu|_{B_{\rm low}})\le s\left(\tau+\frac1{16\tau}\right)
 =\frac s2\qquad\text{for }\tau=\frac14 .
\]

Choose $i$ with $\nu(Q_i)>0$. Applying \eqref{cells} to $\nu_{B_{\rm low}\cap Q_i}$
when $\nu(B_{\rm low}\cap Q_i)>0$ gives
\[
 2s\,\nu(B_{\rm low}\cap Q_i)\le\Ls(\nu|_{B_{\rm low}\cap Q_i})\le\Ls(\nu|_{B_{\rm low}})\le s/2 .
\]
The same bound holds when $\nu(B_{\rm low}\cap Q_i)=0$. Thus
$F'=B_{\rm low}\setminus Q_i$ satisfies
\[
 \nu(F')>\tfrac12-\tfrac14=\tfrac14,\qquad
 \Ls(\omega_{F'})=\frac{\Ls(\nu|_{F'})}{\nu(F')}\le\frac{s/2}{\nu(F')}\le2s .
\]
Each replacement $F\mapsto F'$ satisfies
\[
 \omega(F')>\tfrac14\omega(F),\qquad
 \#\{j:\omega(F'\cap Q_j)>0\}<\#\{j:\omega(F\cap Q_j)>0\}.
\]
There are at most $m$ replacements, which proves \eqref{level}.

Fix $F,u$ as in \eqref{level} and put $\nu=\omega_F$ and $\zeta=Yu/s$.
Since $\int_E|\zeta|\dd\nu\le2$, we have
\[
 \nu\{|\zeta|>8\}\le\tfrac14,\qquad
 \nu\{1/32\le|\zeta|\le8\}\ge\tfrac14 .
\]
For some $\lambda\in\{1,-1,i,-i\}$ the set
\[
 B_\lambda=\{z\in F:1/32\le|\zeta(z)|\le8,\
                       \re(\lambda\zeta(z))\ge|\zeta(z)|/\sqrt2\}
\]
has $\nu(B_\lambda)\ge1/16$, since the four sectors cover the annulus.
Vertical lines are $\nu$-null, so $t\mapsto\nu(B_\lambda\cap\{\re z<t\})$
is continuous. Choose $G\subseteq B_\lambda$ with $\nu(G)=1/16$.

Put $v_G=\lambda s u/8$ and $q=\sqrt{1-1/256}$. Almost everywhere on $G$,
\[
 |1-a^{-1}Yv_G|^2=1-\tfrac14\re(\lambda\zeta)+|\zeta|^2/64
 \le 1-\frac{|\zeta|(8\sqrt2-|\zeta|)}{64}\le q^2 .
\]
Indeed, $r(8\sqrt2-r)$ is concave and exceeds $1/4$ at both endpoints
of $[1/32,8]$. Since $\omega_G=\nu_G$,
\[
 \n{v_G}=s/8,\qquad
 \n{y_{\omega_G}}\le\Ls(\nu_G)\le\frac{\Ls(\nu)}{\nu(G)}\le32s .
\]

Start with $P=E$. While $\omega(P)>1/2$, remove such a $G$ from $P$.
By \eqref{level},
\[
 \frac{4^{-m}}{32}<\omega(G)=\frac{\omega(F)}{16}\le\frac{\omega(P)}{16}.
\]
The lower bound is independent of $P$, so only finitely many removals
are possible. At the last step $\omega(P)>1/2$ and
$\omega(P\setminus G)\ge15\omega(P)/16$. The remainder $R$ therefore satisfies
\[
 15/32<\omega(R)\le1/2,\qquad
 \n{y_{\omega_R}}\le\frac{\Ls(\omega)}{\omega(R)}<3s .
\]

Put $v_R=0$. Let $D$ range over the removed sets and the remainder
$R$. Take $(\gamma,v)=(\omega_D,v_D)$ with probability $\omega(D)$.
Then
\begin{align*}
 \E\gamma&=\sum_D\omega(D)\omega_D=\omega,\qquad
 \n{y_\gamma}^2+\n v^2\le(32^2+1)a,\\
 \E\int_E|1-a^{-1}Yv|\dd\gamma
 &\le q(1-\omega(R))+\omega(R)\le1-\tfrac12(1-q).
\end{align*}
This gives \eqref{law} and \eqref{gain} with $C_0=32^2+1$ and $\eta=(1-q)/2$.
\end{proof}

We apply Lemma~\ref{local} on the level sets of a simple approximation
to $Yh$ and average independent copies of the resulting pair.

\begin{lem}\label{correct}
There are absolute constants $C_1>0$ and $0<\rho<1$ with the following
property. Let $h\in H$, let $\sigma$ be a probability measure and suppose
that $\int_E|Yh|\dd\sigma\le b$ for some $b>0$. Then there exist
$h'\in H$ and a probability measure $\sigma'$ such that
\begin{equation}\label{step}
 \int_E |Yh'|\dd\sigma'\le\rho b,\qquad
 \n{h'-h}^2+\n{y_{\sigma'}-y_\sigma}^2\le C_1 b .
\end{equation}
\end{lem}

\begin{proof}
Take $C_0,\eta$ from Lemma~\ref{local} and put $\eps=\eta b/8$.
Choose a simple Borel function $\varphi_0$ with
$\n{Yh-\varphi_0}_{L^1(E,\sigma)}\le\eps/2$. To avoid division by zero, put
\[
 B=\{\varphi_0=0\},\qquad
 \varphi=\varphi_0+\frac{\eps}{2}\one_B .
\]
Then $\varphi$ never vanishes and
\[
 \int_E|Yh-\varphi|\dd\sigma
 \le\int_E|Yh-\varphi_0|\dd\sigma+\frac{\eps}{2}\sigma(B)
 \le\eps .
\]
Let $P_\ell=\{\varphi=\zeta_\ell\}$ be the level sets of positive
$\sigma$-measure. Put $p_\ell=\sigma(P_\ell)$ and
$\omega_\ell=\sigma_{P_\ell}$. Then
\[
 \sum_\ell p_\ell\omega_\ell=\sigma,\qquad
 \sum_\ell p_\ell|\zeta_\ell|=\int_E|\varphi|\dd\sigma\le b+\eps .
\]
Write $\n g_\sigma=\n g_{L^2(E,\sigma)}$ and $a_\sigma=d\sigma/d\mu$.
Since $\sigma\ll\mu$, representatives of the same element of $L^2(E,\mu)$
agree $\sigma$-almost everywhere. The map
$I_\sigma:L^2(E,\mu)\to L^2(E,\sigma)$, $I_\sigma g=g$, satisfies
\[
 \n{I_\sigma g}_\sigma^2=\int_E|g|^2a_\sigma\dm
 \le\n{a_\sigma}_{L^\infty(E,\mu)}\n g_{L^2(E,\mu)}^2 .
\]
Thus $I_\sigma Y$ is compact. We write $\n{Yv}_\sigma$ for
$\n{I_\sigma Yv}_\sigma$ and keep $Y^*$ for the adjoint in $L^2(E,\mu)$.

The bound in \eqref{law} will keep the scaled corrections in the ball
of radius $M=(C_0\max_\ell|\zeta_\ell|)^{1/2}$. Choose $g_1,\ldots,g_r$
in $L^2(E,\sigma)$ such that
\[
 \{I_\sigma Yv:\n v\le M\}\subseteq\bigcup_{i=1}^r B(g_i,\eps/2).
\]
With $r$ fixed, take an integer
\[
 N\ge\max\left\{2,\ \max_\ell\frac{\Ls(\omega_\ell)^2}{|\zeta_\ell|},\
              \left(\frac{rM\Ls(\sigma)}{\eps}\right)^2\right\}.
\]
Choose $\ell$ with probability $p_\ell$. Given $\ell$, apply
Lemma~\ref{local} to $\omega_\ell$ with $a=N|\zeta_\ell|$.
Write $(\gamma,u)$ for the resulting pair. To correct the value
$\zeta_\ell$, set
\[
 v=\frac{\zeta_\ell}{|\zeta_\ell|}\frac{u}{\sqrt N}.
\]
Under the conditional law given $\ell$,
$\E[\gamma(P_\ell^c)\mid\ell]=\omega_\ell(P_\ell^c)=0$. Thus
$\gamma(P_\ell)=1$ almost surely, and
\[
 \varphi-\frac{Yv}{\sqrt N}
 =\zeta_\ell\left(1-\frac{Yu}{N|\zeta_\ell|}\right)
 \qquad\gamma\text{-almost everywhere}.
\]
By \eqref{law} and \eqref{gain},
\begin{align*}
 \E\gamma&=\sum_\ell p_\ell\omega_\ell=\sigma,\\
 \E\int_E\left|\varphi-\frac{Yv}{\sqrt N}\right|\dd\gamma
 &=\sum_\ell p_\ell|\zeta_\ell|\,
 \E\left[\int_E\left|1-\frac{Yu}{N|\zeta_\ell|}\right|\dd\gamma
             \,\middle|\,\ell\right]
 \le(1-\eta)\sum_\ell p_\ell|\zeta_\ell| .
\end{align*}
Consequently,
\begin{align}
 \E\int_E\left|Yh-\frac{Yv}{\sqrt N}\right|\dd\gamma
 &\le \int_E|Yh-\varphi|\dd\sigma
          +\E\int_E\left|\varphi-\frac{Yv}{\sqrt N}\right|\dd\gamma\notag\\
 &\le \eps+(1-\eta)(b+\eps)\le(1-\eta)b+2\eps .\label{single}
\end{align}
Dividing the bound in \eqref{law} by $N$ gives
$\n v^2+N^{-1}\n{y_\gamma}^2\le C_0|\zeta_\ell|$. Hence
\begin{equation}\label{second}
 \n v\le M,\qquad
 \E\left(\n v^2+\frac{\n{y_\gamma}^2}{N}\right)
 \le C_0\sum_\ell p_\ell|\zeta_\ell|\le2C_0b .
\end{equation}
To center the correction while keeping its image small, group the
vectors according to the balls chosen above.
Let $D_i$ be the event that the $i$th ball is the first to contain
$I_\sigma Yv$. Omitting null events, put
\[
 c_i=\frac{\E[\one_{D_i}v]}{\mathbb P(D_i)},\qquad
 m=c_i\ \text{on }D_i,\qquad w=v-m .
\]
By convexity, $I_\sigma Yc_i$ belongs to the same ball $B(g_i,\eps/2)$
as $I_\sigma Yv$ on $D_i$.
In particular,
\[
 \n{c_i}\le M,\qquad
 \n{Yw}_\sigma\le\n{I_\sigma Yv-g_i}_\sigma+\n{I_\sigma Yc_i-g_i}_\sigma\le\eps .
\]
Since $\E[\one_{D_i}w]=\E[\one_{D_i}v]-\mathbb P(D_i)c_i=0$, we get
\[
 \E w=0,\qquad
 \E\ip wm=\sum_i\ip{\E[\one_{D_i}w]}{c_i}=0,\qquad
 \E\n w^2=\E\n v^2-\E\n m^2\le\E\n v^2 .
\]
The mean $m$ may depend on $\gamma$. Dropping the indicators before
using $\E\gamma=\sigma$ gives
\begin{align}
 \frac1{\sqrt N}\E\int_E|Ym|\dd\gamma
 &=\frac1{\sqrt N}\sum_i\E\left[\one_{D_i}\int_E|Yc_i|\dd\gamma\right]\notag\\
 &\le\frac1{\sqrt N}\sum_i\E\int_E|Yc_i|\dd\gamma
 =\frac1{\sqrt N}\sum_i\int_E|Yc_i|\dd\sigma\notag\\
 &\le\frac1{\sqrt N}\sum_i\Ls(\sigma)\n{c_i}
 \le\frac{rM\Ls(\sigma)}{\sqrt N}\le\eps .\label{meanerror}
\end{align}

Take $N$ independent copies $(\gamma_j,v_j,m_j,w_j)$ of $(\gamma,v,m,w)$.
Set
\[
 h'=h-\frac1{\sqrt N}\sum_{j=1}^N w_j,\qquad
 \sigma'=\frac1N\sum_{j=1}^N\gamma_j,\qquad
 d^2=\n{h'-h}^2+\n{y_{\sigma'}-y_\sigma}^2 .
\]
The density of $\sigma'$ is the average of $N$ bounded probability
densities. By linearity of $Y^*$ and $\E\gamma=\sigma$,
\[
 y_{\sigma'}-y_\sigma=\frac1N\sum_{j=1}^N(y_{\gamma_j}-y_\sigma),
 \qquad \E y_\gamma=y_\sigma .
\]
For $i\ne j$, $\E\ip{w_i}{w_j}=\ip{\E w_i}{\E w_j}=0$.
The same holds for the vectors $y_{\gamma_j}-y_\sigma$. By \eqref{second},
\begin{align*}
 \E d^2
 &=\frac1N\sum_{j=1}^N\E\n{w_j}^2
   +\frac1{N^2}\sum_{j=1}^N\E\n{y_{\gamma_j}-y_\sigma}^2\\
 &=\E\n w^2+\frac1N\big(\E\n{y_\gamma}^2-\n{y_\sigma}^2\big)
 \le2C_0b .
\end{align*}

Since $h'$ is symmetric in the $N$ copies,
\[
 \E\int_E|Yh'|\dd\sigma'
 =\frac1N\sum_{j=1}^N\E\int_E|Yh'|\dd\gamma_j
 =\E\int_E|Yh'|\dd\gamma_1 .
\]
To apply \eqref{single} with $\gamma_1$, write
\[
 Yh'=Yh-\frac{Yv_1}{\sqrt N}+\frac{Ym_1}{\sqrt N}
                 -\frac1{\sqrt N}\sum_{j=2}^N Yw_j .
\]
Put $S_N=N^{-1/2}\sum_{j=2}^N Yw_j$. Since $\gamma_1$ is independent
of $(w_2,\ldots,w_N)$ and $\E\gamma_1=\sigma$,
\[
 \E\left[\int_E|S_N|^2\dd\gamma_1\,\middle|\,w_2,\ldots,w_N\right]
 =\int_E|S_N|^2\dd\sigma .
\]
The cross terms vanish by independence and $\E w_j=0$. Thus
\begin{align*}
 \E\int_E |S_N|^2\dd\gamma_1
 &=\frac1N\E\left\|\sum_{j=2}^N Yw_j\right\|_\sigma^2\\
 &=\frac1N\sum_{j=2}^N\E\n{Yw_j}_\sigma^2
 =\frac{N-1}{N}\E\n{Yw}_\sigma^2\le\eps^2 .
\end{align*}
Applying Cauchy--Schwarz to $\gamma_1$ and then to the expectation gives
\[
 \E\int_E |S_N|\dd\gamma_1
 \le\left(\E\int_E|S_N|^2\dd\gamma_1\right)^{1/2}\le\eps .
\]
Combining this with \eqref{single} and \eqref{meanerror}, we obtain
\begin{align*}
 \E\int_E|Yh'|\dd\sigma'
 &\le \E\int_E\left|Yh-\frac{Yv_1}{\sqrt N}\right|\dd\gamma_1
   +\frac1{\sqrt N}\E\int_E|Ym_1|\dd\gamma_1+\eps\\
 &\le (1-\eta)b+4\eps=(1-\eta/2)b .
\end{align*}
To obtain both estimates for the same outcome, observe that
\[
 \E\left(\int_E |Yh'|\dd\sigma'+\frac{\eta}{8C_0}d^2\right)
 \le(1-\eta/2)b+\eta b/4=(1-\eta/4)b .
\]
Choose an outcome for which the expression in parentheses is at most
$(1-\eta/4)b$. Then
\[
 \int_E |Yh'|\dd\sigma'\le(1-\eta/4)b,\qquad
 d^2\le\frac{8C_0}{\eta}(1-\eta/4)b\le\frac{8C_0}{\eta}b .
\]
This proves \eqref{step} with $\rho=1-\eta/4$ and $C_1=8C_0/\eta$.
\end{proof}

\begin{proof}[Proof of Theorem~\ref{main}]
With $E,\psi,Y,x$ as in Lemma~\ref{construction}, choose
$z_0\in\operatorname{supp}(\mu|_E)$ and set $h_0=(A-z_0I)x$.
By \eqref{intertwine},
\[
 Yh_0=(M_z-z_0I)Yx=z-z_0,\qquad
 \n{Yh_0}_{L^2(E,\mu)}^2=\int_E|z-z_0|^2\dm(z)>0 .
\]
In particular, $h_0\ne0$. With $C_1,\rho$ as in Lemma~\ref{correct},
choose $r>0$ so small that
\[
                 \frac{\sqrt{C_1r}}{1-\sqrt\rho}<\frac{\n{h_0}}2 .
\]
Set $E_r=E\cap B(z_0,r)$. As $\mu(E_r)>0$, the probability measure
$\sigma_0=\mu|_{E_r}/\mu(E_r)$ satisfies
\[
 \frac{d\sigma_0}{d\mu}=\frac{\one_{E_r}}{\mu(E_r)},\qquad
 \int_E|Yh_0|\dd\sigma_0=\frac1{\mu(E_r)}\int_{E_r}|z-z_0|\dm(z)\le r .
\]

Set $b_j=r\rho^j$ for $j\ge0$. Suppose that $h_j$ and $\sigma_j$
have been chosen with $\int_E|Yh_j|\dd\sigma_j\le b_j$.
Apply Lemma~\ref{correct} to this pair with $b=b_j$. Writing
$y_j=y_{\sigma_j}$, we obtain $h_{j+1}$ and $\sigma_{j+1}$ such that
\begin{align*}
 \int_E|Yh_{j+1}|\dd\sigma_{j+1}&\le\rho b_j=b_{j+1},\\
 \n{h_{j+1}-h_j}^2+\n{y_{j+1}-y_j}^2&\le C_1r\rho^j .
\end{align*}
Each $\sigma_{j+1}$ again has bounded density, so the induction continues.
For $n>m\ge0$,
\[
 \max\{\n{h_n-h_m},\n{y_n-y_m}\}
 \le\sqrt{C_1r}\sum_{j=m}^{n-1}\rho^{j/2}
 \le\frac{\sqrt{C_1r}\,\rho^{m/2}}{1-\sqrt\rho}.
\]
Thus $h_j\to h$ and $y_j\to y$ in $H$. Taking $m=0$ and letting
$n\to\infty$ gives
\[
 \n{h-h_0}\le\frac{\sqrt{C_1r}}{1-\sqrt\rho}<\frac{\n{h_0}}2,
 \qquad \n h>\frac{\n{h_0}}2 .
\]
Also $\ip xy=\lim_j\ip{x}{y_j}=\lim_j\int_E Yx\dd\sigma_j=1$, so $y\ne0$.

Fix $p\in\C[z]$. By \eqref{intertwine},
\[
 |\ip{p(T)h_j}{y_j}|
 =\left|\int_E(p\circ\psi)Yh_j\dd\sigma_j\right|
 \le \max_E|p\circ\psi|\,r\rho^j\longrightarrow0 .
\]
Moreover,
\[
 |\ip{p(T)h_j}{y_j}-\ip{p(T)h}y|
 \le\n{p(T)}\big(\n{h_j-h}\sup_n\n{y_n}+\n h\n{y_j-y}\big)\longrightarrow0 .
\]
Thus $\ip{p(T)h}y=0$ for every $p$, and
\[
 0\ne h\in\mathcal M:=\overline{\{p(T)h:p\in\C[z]\}}\subseteq y^\perp\ne H .
\]
The identity $Tp(T)h=(zp)(T)h$ gives $T\mathcal M\subseteq\mathcal M$.
For $B=T^*$, apply the argument to $T^*$ and take the orthogonal complement.
\end{proof}

\medskip
\noindent\textbf{Acknowledgements.}
The authors used OpenAI's ChatGPT to help develop and check mathematical
arguments, search the literature and revise the manuscript.

\end{document}